\documentclass[11pt]{amsart}

\usepackage[letterpaper,margin=1.15in]{geometry}

\usepackage[T1]{fontenc}
\usepackage{lmodern}
\usepackage{amsmath,amssymb,amsthm,mathtools}
\usepackage{enumitem}
\usepackage[numbers,sort&compress]{natbib}
\usepackage[colorlinks=true,linkcolor=blue,citecolor=blue,urlcolor=blue]{hyperref}

\newcommand*{\doi}[1]{\href{https://doi.org/#1}{\nolinkurl{https://doi.org/#1}}}

\newtheorem{theorem}{Theorem}[section]
\newtheorem{proposition}[theorem]{Proposition}
\newtheorem{lemma}[theorem]{Lemma}
\newtheorem{corollary}[theorem]{Corollary}
\newtheorem{conjecture}[theorem]{Conjecture}
\theoremstyle{definition}
\newtheorem{definition}[theorem]{Definition}
\theoremstyle{remark}
\newtheorem{remark}[theorem]{Remark}
\numberwithin{equation}{section}

\newcommand{\R}{\mathbb{R}}
\newcommand{\N}{\mathbb{N}}
\newcommand{\cA}{\mathcal{A}}
\newcommand{\cK}{\mathcal{K}}
\newcommand{\cU}{\mathcal{U}}
\newcommand{\cE}{\mathcal{E}}
\newcommand{\cL}{\mathcal{L}}
\newcommand{\eps}{\varepsilon}
\newcommand{\abs}[1]{\lvert #1\rvert}
\newcommand{\norm}[1]{\lVert #1\rVert}
\newcommand{\ip}[2]{\langle #1,#2\rangle}
\newcommand{\dd}{\,\mathrm{d}}
\newcommand{\wto}{\rightharpoonup}
\newcommand{\HH}{\mathsf{H}}
\DeclareMathOperator{\dist}{dist}
\DeclareMathOperator{\diam}{diam}
\DeclareMathOperator{\sgn}{sgn}
\DeclareMathOperator{\dimB}{dim_B}
\DeclareMathOperator{\gen}{gen}
\DeclareMathOperator{\spn}{span}

\begin{document}

\title[Sharp entropy bounds for attractors without uniqueness]{Sharp Entropy Bounds for Global Attractors of Evolution Inclusions without Uniqueness}

\author{Pavlo O. Kasyanov}
\address{Institute for Applied System Analysis, 37 Beresteiskyi Ave., Build.~35, Kyiv 03056, Ukraine}
\address{Kyiv School of Economics, 3 Mykoly Shpaka St., Kyiv, Ukraine}
\address{Department of Applied Mathematics and Statistics, Stony Brook University, Stony Brook, NY 11794-3600, USA}
\email{pkasyanov@kse.org.ua}


\begin{abstract}
We study the Kolmogorov $\eps$-entropy $\HH_\eps$ of the global attractor $\cA$ of an evolution inclusion $u'+A(u)\ni f$ in a Gelfand triple with compact embedding $V\subset H$, when the Cauchy problem is not uniquely solvable and no solution semigroup, Lipschitz estimate or linearization is available. The only quantitative hypothesis is an energy inequality with a defect for differences of solutions, $\tfrac12\frac{\dd}{\dd t}\abs{u-v}^2+a\norm{u-v}_V^p\le D(\abs{u-v})$. A covering argument, which selects for every finite packing of $\cA$ one time at which half of its points are close in $V$, yields the recursion $N_{r/2}(\cA)\le 2N_r(\cA)\,N_{\delta(r)}(B_V;H)$ with $\delta(r)\simeq r\,D(3r)^{-1/p}$. If $p=2$ and the eigenvalues of the energy form satisfy $\lambda_j\ge c_\lambda j^{2/d}$, then $\HH_\eps=O(\eps^{-d(2-q)/2})$ for $D(s)=O(s^q)$, $q\in(0,2)$, and $\cA$ has finite fractal dimension for $D(s)\le Ks^2$. The first bound is sharp: for every $d>0$ and every such $q$ the class contains an equation, with nonunique solutions and a single equilibrium, for which $\HH_\eps\ge c\,\eps^{-d(2-q)/2}$. Both the coercive term and the norm of $H$ in the defect are necessary. The number of modes that determine a state up to $\eps$ is of the same optimal order. For a reaction--diffusion equation with the non-Lipschitz source $\abs u^\gamma\sgn u$ we prove nonuniqueness and two-sided polynomial entropy bounds with different exponents.
\end{abstract}

\maketitle

\section{Introduction}\label{sec:intro}

\subsection{Problem and motivation}\label{ss:problem}
Let $V\subset H\subset V^*$ be a Gelfand triple with compact embedding $V\subset H$, and consider the autonomous evolution inclusion
\begin{equation}\label{eq:incl}
u'(t)+A(u(t))\ni f ,\qquad A\colon V\rightrightarrows V^*,\quad f\in V^* .
\end{equation}
Under a sign condition and a growth condition on $A$ its weak solutions are dissipative in $H$, and under a pseudomonotonicity assumption the multivalued semiflow of all weak solutions has a compact global attractor $\cA$ \cite{MV98,Kas11,ZKKVZ12,KKV14a}. The Cauchy problem for \eqref{eq:incl} is in general not uniquely solvable. We estimate the size of $\cA$ in this situation, from above and from below.

The size of $\cA$ is measured by its Kolmogorov $\eps$-entropy $\HH_\eps(\cA)=\ln N_\eps(\cA)$, where $N_\eps(\cA)$ is the least number of balls of radius $\eps$ in $H$ that cover $\cA$ \cite{KT59}. A bound $\HH_\eps(\cA)=O(\ln(1/\eps))$ means that $\cA$ has finite fractal dimension; when the dimension is infinite, the growth rate of $\HH_\eps(\cA)$ as $\eps\downarrow0$ is the natural quantitative characteristic of the attractor \cite{VC03,MZ08,Zel23}.

Our only quantitative hypothesis is the following inequality: for all $u,v\in V$, $\xi\in A(u)$, $\eta\in A(v)$,
\begin{equation}\label{eq:intro-defect}
\ip{\xi-\eta}{u-v}\ \ge\ a\norm{u-v}_V^p-D(\abs{u-v}),
\end{equation}
where $a>0$, $\abs{\cdot}$ is the norm of $H$, and the \emph{defect} $D\ge0$ is nondecreasing with $D(0)=0$. It is a quantitative form of the semibounded variation condition of \cite{Dub68,KMV08,ZMK11}; the defect measures the failure of uniform monotonicity. For two weak solutions $u,v$ of \eqref{eq:incl} it gives
\begin{equation}\label{eq:intro-ode}
\tfrac12\frac{\dd}{\dd t}\abs{u-v}^2+a\norm{u-v}_V^p\le D(\abs{u-v}) .
\end{equation}
If $D(s)\le Ks^2$, solutions are unique. For $D(s)=Ks^q$ with $q<2$ uniqueness fails in general, and $\cA$ may have infinite fractal dimension. Such defects are produced by lower-order terms that are H\"older but not Lipschitz continuous: for the reaction--diffusion equation
\begin{equation}\label{eq:intro-RD}
u_t-\Delta u+\abs u^{p-2}u-\abs u^\gamma\sgn u=h,\qquad 0<\gamma<1,
\end{equation}
in a bounded domain, \eqref{eq:intro-ode} holds with the exponent $2$ on the left-hand side and $D(s)=Ks^{1+\gamma}$ (in \eqref{eq:intro-RD} the letter $p\ge2$ denotes the power of the absorption term).

\subsection{Existing results and the role of uniqueness}\label{ss:background}
Global attractors of multivalued semiflows and of evolution inclusions without uniqueness are well understood qualitatively \cite{MV98,Val01,CV02,Kas11,ZKKVZ12,KKV14a,KKV14b}; quantitative information is much scarcer. The classical routes to finite dimensionality (volume contraction \cite{CFT85,Tem97}, squeezing and smoothing properties \cite{Lad85,Mane81}, the method of $\ell$-trajectories \cite{MP02,FP10}, and quasi-stability \cite{CL08,Chu15}) work with a single-valued semigroup and use its differentiability or a Lipschitz estimate, in a stronger norm, for differences of solutions and of their time derivatives. Entropy estimates for attractors of infinite fractal dimension are known for equations in unbounded domains \cite{Zel01,VC03} and for degenerate equations in bounded domains \cite{EZ08,EO07,EO11}; see the surveys \cite{MZ08,Zel23}. For multivalued reaction--diffusion equations Valero \cite{Val00} gave an example of an attractor of infinite fractal dimension and sufficient conditions for finite dimension (see also \cite{BV99}), and \cite{CKV25} contains dimension estimates for a reaction--diffusion equation without uniqueness.

Without uniqueness the classical tools fail at the first step. The multivalued semiflow maps points to sets, so there is no solution operator to differentiate, and its attractor is in general only negatively semi-invariant. Solutions issuing from the same point separate, which excludes both a Lipschitz estimate $\abs{u(t)-v(t)}\le L\abs{u(0)-v(0)}$ and a smoothing estimate $\norm{u(t)-v(t)}_V\le L\abs{u(0)-v(0)}$. Moreover, for a non-Lipschitz or multivalued $A$ the time derivative of $u-v$ is not controlled by a Lipschitz function of $u-v$, as the methods of $\ell$-trajectories and of quasi-stability require. What survives is the scalar inequality \eqref{eq:intro-ode}. We therefore ask \emph{which bounds for $\HH_\eps(\cA)$ follow from \eqref{eq:intro-ode} alone, and whether they are optimal}. We are not aware of entropy rates for attractors of infinite fractal dimension that are generated by the nonuniqueness of a nondegenerate problem in a bounded domain.

\subsection{Main results}\label{ss:main}
Our object is the set
\[
\cA=\{u(0):\ u \text{ is a bounded complete trajectory of \eqref{eq:incl}}\},
\]
which under the sign condition coincides with the global attractor of the multivalued semiflow of all weak solutions whenever the latter exists (Proposition~\ref{prop:attr}). The upper bounds use neither existence, nor closedness, nor concatenation of solutions: they hold for $\cA(\cU)=\{u(0):u\in\cU\}$, where $\cU$ is any translation invariant family of functions $\R\to H$ that is bounded in $H$ and whose differences satisfy \eqref{eq:intro-ode} (a \emph{$(p,a,D)$-family}, Definition~\ref{def:family}). Let $B_V$ be the closed unit ball of $V$, $N_\rho(B_V;H)$ its covering numbers in $H$, and $\dimB$ the fractal dimension.

\begin{theorem}[Upper bounds]\label{thm:A}
Let $\cU$ be a $(p,a,D)$-family and $\cA=\cA(\cU)$.
\begin{enumerate}[label=\textup{(\alph*)}]
\item For every $r>0$,
\[
N_{r/2}(\cA)\le 2\,N_r(\cA)\,N_{\delta(r)}(B_V;H),\qquad \delta(r)=\tfrac18\Bigl(\frac{a}{768}\Bigr)^{1/p}\frac{r}{D(3r)^{1/p}} .
\]
\item Let $p=2$, let $V$ be a Hilbert space, and let the eigenvalues of the form $\norm{\cdot}_V^2$ with respect to $H$ satisfy $\lambda_j\ge c_\lambda j^{2/d}$ with some $d>0$. Then, as $\eps\downarrow0$,
\begin{align*}
D(s)=o(s)\ &\Longrightarrow\ \HH_\eps(\cA)=o(\eps^{-d/2}),\\
D(s)=O(s^q),\ 0<q<2\ &\Longrightarrow\ \HH_\eps(\cA)=O(\eps^{-d(2-q)/2}),\\
D(s)\le Ks^2\ &\Longrightarrow\ \dimB\cA\le 1+C_d'\bigl(K/(ac_\lambda)\bigr)^{d/2},
\end{align*}
where $C_d'$ depends only on $d$.
\end{enumerate}
\end{theorem}

Part (a) is Theorem~\ref{thm:cover} and part (b) is Theorem~\ref{thm:spectral}. To prove (a) we transport a finite $r/2$-separated set of terminal states backward over a time $t_r\simeq r^2/D(3r)$, during which separations change by at most a fixed factor, and use the integrated coercive term in \eqref{eq:intro-ode} to find \emph{one} time at which at least half of the points lie in a common $V$-ball of radius $\simeq(r^{2}/t_r)^{1/p}$. This selection of a common time replaces the smoothing estimate of the classical theory; no time derivative of a difference is estimated.

\begin{theorem}[Sharpness]\label{thm:B}
For every $d>0$ and $0<q<2$ there is a single-valued continuous operator on $H=\ell^2(\N;\R^2)$ satisfying a sign condition, a linear growth condition and \eqref{eq:intro-defect} with $p=2$ and $D(s)=Ks^q$, in a Hilbert space $V$ whose eigenvalues satisfy $\lambda_j\ge c_\lambda j^{2/d}$, such that $0$ is the only equilibrium, the Cauchy problem at $0$ is not uniquely solvable, and for every $T>0$ the set $\mathcal R_T(0)$ of values at time $T$ of the solutions starting at $0$ satisfies
\[
c_T\,\eps^{-d(2-q)/2}\le\HH_\eps(\mathcal R_T(0))\le\HH_\eps(\cA)\le C\eps^{-d(2-q)/2}\qquad(0<\eps\le\eps_T).
\]
\end{theorem}

This is Theorem~\ref{thm:single}; a simpler example, with an attractor consisting of equilibria, is Theorem~\ref{thm:sharp}. The word \emph{sharp} in the title refers to Theorems~\ref{thm:A}(b) and~\ref{thm:B} and means the following. The bound $O(\eps^{-d(2-q)/2})$ holds for every family in the class determined by $p=2$, the spectral exponent $d$ and a defect of order $s^q$; the exponent $d(2-q)/2$ is attained by members of this class for every $d>0$ and $q\in(0,2)$, without a logarithmic loss; and for these members the entropy is determined up to multiplicative constants. We claim neither an asymptotic equivalence, nor optimal constants, nor a lower bound for every member of the class.

The remaining results complement these theorems. The hypotheses are necessary: without the coercive term in \eqref{eq:intro-ode} only a one-shot bound survives, which for monotone operators gives the exponent $d$ of the unit ball of $V$, and this exponent is attained (Theorem~\ref{thm:oneshot}, Proposition~\ref{prop:ball}); if the defect is measured by an arbitrary compact seminorm of $V$ instead of the norm of $H$, then $\HH_\eps(\cA)=o(\eps^{-d})$, and every exponent below $d$ occurs (Proposition~\ref{prop:noseminorm}). The same scale function governs approximate determining modes: with $\Phi(\eps)=\sup_{\eps\le s\le B}D(s)/s^2$, $B\ge\diam\cA$, and $p=2$, the first $n$ modes determine a state of $\cA$ with accuracy $\eps$ as soon as $a\lambda_{n+1}>\Phi(\eps)$, and for $D(s)=Ks^q$ the resulting number $O(\eps^{-d(2-q)/2})$ of functionals cannot be lowered in general (Section~\ref{sec:det}, Proposition~\ref{prop:Nopt}).

For \eqref{eq:intro-RD} in a bounded domain $\Omega\subset\R^d$ with Dirichlet boundary conditions we obtain $\HH_\eps(\cA)=O(\eps^{-d(1-\gamma)/2})$ (Theorem~\ref{thm:RDupper}). For $h=0$ we prove that the Cauchy problem at $0$ has infinitely many solutions and, by a genus argument combined with a fractional regularity estimate, that $\HH_\eps(\cA)\ge c\,\eps^{-\mathsf d}$ for every exponent
\[
\mathsf d<\underline{\mathsf d}_\gamma=\frac{2d(1-\gamma)(2+\gamma)}{4(2+\gamma)+d\gamma(1+\gamma)}
\]
(Theorem~\ref{thm:RDlower}). Since $\underline{\mathsf d}_\gamma<d(1-\gamma)/2$, the two exponents do not coincide: the attractor has infinite fractal dimension and polynomial entropy, but whether the upper bound is attained for this equation is open (Conjecture~\ref{conj:RD}). Finally, for reaction--diffusion problems with a maximal monotone graph the quadratic case of Theorem~\ref{thm:A} gives $\dimB\cA\le1+C_d^*\abs\Omega(L/\nu)^{d/2}$, where $L$ is the one-sided Lipschitz constant of the reaction term and $\nu$ is the diffusion coefficient, in every solution class in which differences of solutions are admissible test functions (Corollary~\ref{cor:PPZ}).

\subsection{Relation to previous work}\label{ss:literature}
Iterating a covering over dyadic scales is classical: it underlies the covering proofs of finite fractal dimension since \cite{Lad85,Mane81}, and for a quadratic defect our time step $t\simeq1/K$ is the classical one. To the best of our knowledge, the following elements are new: the selection of a common time for a positive fraction of a packing; the scale-dependent time step $t_r\simeq r^2/D(3r)$ for subquadratic defects; the resulting entropy exponents for non-Lipschitz and multivalued problems; and the examples showing that these exponents are optimal. In contrast to \cite{Zel01,VC03,EZ08,EO07,EO11}, the principal part is nondegenerate and the domain is bounded: the complexity is created by a lower-order term whose defect vanishes more slowly than quadratically at small scales.

The closest results on finite dimensionality without smoothness are obtained by the method of $\ell$-trajectories \cite{MP02,FP10}. Recently Pra\v{z}\'ak, Priyasad and Zelina \cite{PPZ26} proved, for $u_t-\nu\Delta u+\sigma=f(u)$ with a maximal monotone graph, a bound for $\dimB\cA$ of order $L^{d}\ln^2L$ and noted that the gap to the order $(L/\nu)^{d/2}$ known for smooth nonlinearities remains open. If the weak solutions of \cite{PPZ26} admit differences as test functions, as the proof of uniqueness given there indicates, then Corollary~\ref{cor:PPZ} closes this gap in the exponent (Subsection~\ref{ss:graph}).

Determining modes go back to Foias and Prodi \cite{FP67}; see \cite{CJT97,Chu98} for general functionals and \cite{AOT14} for data assimilation. The statement that the dynamics of a reaction--diffusion inclusion is finite-dimensional up to a small parameter is due to Gorban, Kasyanov and Paliichuk \cite{GKP16}; Section~\ref{sec:det} gives a quantitative counterpart in a bounded domain.

\subsection{Organization of the paper}\label{ss:organization}
Section~\ref{sec:setting} fixes the notation and the hypotheses and collects the elementary properties of weak solutions and of the defect inequality. Section~\ref{sec:cover} contains the covering recursion and two variants of it. Section~\ref{sec:rates} derives the upper entropy bounds, including a version for Banach spaces and general exponents, and Section~\ref{sec:det} the results on approximate determining functionals. Section~\ref{sec:sharp} constructs the examples that attain the exponents and shows that the hypotheses cannot be dropped. Section~\ref{sec:appl} treats reaction--diffusion problems, and Section~\ref{sec:concl} contains concluding remarks and open problems.

\section{Preliminaries and framework}\label{sec:setting}

This section fixes the notation and the hypotheses on the inclusion \eqref{eq:incl} and records the properties of weak solutions that are used later. Only the inequality for differences (Lemma~\ref{lem:diff}) is needed for the upper bounds of Sections~\ref{sec:cover}--\ref{sec:det}.

\subsection{Notation, covering numbers and entropy}\label{ss:notation}

$H$ is a real separable Hilbert space with norm $\abs{\cdot}$ and inner product $(\cdot,\cdot)$. For a bounded set $\mathcal S\subset H$ and $r>0$, $N_r(\mathcal S)$ is the least number of closed balls of radius $r$ (centers in $H$) covering $\mathcal S$, $\HH_r(\mathcal S)=\ln N_r(\mathcal S)$, and $M_r(\mathcal S)$ is the supremum of the cardinalities of subsets of $\mathcal S$ whose points have mutual distances $>r$. Then
\begin{equation}\label{eq:NM}
N_r(\mathcal S)\le M_r(\mathcal S)\le N_{r/2}(\mathcal S).
\end{equation}
The upper box-counting (fractal) dimension and the \emph{metric order} \cite{KT59} of $\mathcal S$ are, respectively,
\[
\dimB\mathcal S=\limsup_{r\downarrow0}\frac{\HH_r(\mathcal S)}{\ln(1/r)}\qquad\text{and}\qquad\limsup_{r\downarrow0}\frac{\ln\HH_r(\mathcal S)}{\ln(1/r)} .
\] For a Banach space $V$ embedded in $H$ we write $N_\rho(B_V;H)$ for the covering numbers in $H$ of its closed unit ball $B_V$. A letter followed by an argument, as in $C_R(t)$, $C(t)$, $D(s)$, denotes a modulus; $c_\lambda$ is the constant of the spectral condition \eqref{eq:weyl}; generic constants are denoted by $C,c,c'$, may change from line to line, and never depend on the resolution $\eps$ or on the scale $r$.

\smallskip\noindent\emph{Spectral spaces.} We say that $V$ is \emph{spectral} if there are an orthonormal basis $(e_j)_{j\ge1}$ of $H$ and numbers $0<\lambda_1\le\lambda_2\le\dots\to\infty$ such that
\begin{equation}\label{eq:spectral}
V=\Bigl\{x\in H:\ \norm x_V^2:=\sum_{j\ge1}\lambda_j(x,e_j)^2<\infty\Bigr\}.
\end{equation}
We write $P_n$ for the orthogonal projection onto $\spn\{e_1,\dots,e_n\}$ ($P_0=0$), $Q_n=I-P_n$, and $\Lambda$ for the operator $\Lambda e_j=\lambda_je_j$. The growth of the spectrum is measured by
\begin{equation}\label{eq:weyl}
\lambda_j\ge c_\lambda\,j^{2/d}\qquad(j\ge1)
\end{equation}
with some $c_\lambda>0$ and a (not necessarily integer) $d>0$. For the Dirichlet Laplacian on a bounded open set $\Omega\subset\R^N$, \eqref{eq:weyl} holds with $d=N$ and $c_\lambda=c_N\abs\Omega^{-2/N}$ by the Li--Yau inequality \cite{LY83}, with the constant $c_N$ given in \eqref{eq:LiYau}; for an elliptic form of order $2k$ in dimension $N$ one has $d=N/k$.

\smallskip\noindent\emph{Compact seminorms.} A continuous seminorm $\mu$ on a reflexive Banach space $V$ is called \emph{compact} if $w_n\wto0$ in $V$ implies $\mu(w_n)\to0$. If $V$ is compactly embedded in a normed space $Z$, then $\norm{\cdot}_Z$ is a compact norm on $V$; more generally, $\norm{T\cdot}_Z$ is a compact seminorm for every compact linear operator $T\colon V\to Z$.

\subsection{The evolution inclusion}\label{ss:inclusion}
We state the hypotheses, define weak solutions and the set $\cA$, and prove the two lemmas on which all later estimates rest.

Whenever the inclusion \eqref{eq:incl} is considered, $V$ is a real reflexive separable Banach space with norm $\norm{\cdot}$, densely and compactly embedded in $H$; identifying $H$ with its dual we have $V\subset H\subset V^*$, and $\ip{\cdot}{\cdot}$ denotes the pairing of $V^*$ and $V$. We fix $p\ge2$, $p'=p/(p-1)$, $f\in V^*$, and a map $A\colon V\rightrightarrows V^*$ with nonempty values. The following conditions will be used; they are always stated for all $u,v\in V$, $\xi\in A(u)$, $\eta\in A(v)$.
\begin{itemize}[leftmargin=3.2em]
\item[(H1)] \emph{Sign condition:} $\ip{\xi}{u}\ge\alpha\norm{u}^p-c_0$ with $\alpha>0$, $c_0\ge0$.
\item[(H2)] \emph{Growth condition:} $\norm{\xi}_{V^*}\le c_1+c_2\norm{u}^{p-1}$.
\item[(H3)] \emph{Defect without coercivity:} $\ip{\xi-\eta}{u-v}\ge-C(\mu(u-v))$, $\mu$ a compact seminorm on $V$.
\item[(H4)] \emph{Coercive defect inequality:} $\ip{\xi-\eta}{u-v}\ge a\norm{u-v}^p-C(\mu(u-v))$ with $a>0$.
\item[(H4$_H$)] \emph{Phase form:} $\ip{\xi-\eta}{u-v}\ge a\norm{u-v}^p-D(\abs{u-v})$ with $a>0$.
\end{itemize}

Here $C,D\colon[0,\infty)\to[0,\infty)$ are nondecreasing with $C(0)=D(0)=0$. Condition (H4$_H$) is the hypothesis \eqref{eq:intro-defect}; (H3) and (H4) serve only to show that neither the coercive term nor the norm of $H$ in the defect can be dispensed with (Theorem~\ref{thm:oneshot}, Propositions~\ref{prop:ball} and~\ref{prop:noseminorm}). Condition (H3) is a uniform version of \emph{semibounded variation} in the sense of \cite{Dub68,KMV08,ZMK11}, where one requires, for every $R>0$,
\begin{equation}\label{eq:sbv}
\ip{\xi-\eta}{u-v}\ge -C_R(\mu(u-v))\qquad\text{whenever }\norm{u},\norm{v}\le R,
\end{equation}
with moduli such that $C_R(t)/t\to0$ as $t\downarrow0$. The requirement $C_R(t)=o(t)$ serves the existence theory, where it yields pseudomonotonicity \cite{KMV08,ZMK11}; it plays no role in our estimates and is not imposed. The dependence of the modulus on a radius measured in $V$ is discussed in Subsection~\ref{ss:Rdep}.

For example, let $A=A_0+T^*\mathcal NT$, where $\ip{\xi_0-\eta_0}{u-v}\ge a\norm{u-v}^p$ for $\xi_0\in A_0(u)$, $\eta_0\in A_0(v)$, $T\colon V\to Z$ is a compact linear operator into a Banach space $Z$, and $\norm{\mathcal Nz-\mathcal Nz'}_{Z^*}\le L\norm{z-z'}_Z^\theta$ with $0<\theta\le1$. Since $\ip{T^*\mathcal NTu-T^*\mathcal NTv}{u-v}=\ip{\mathcal NTu-\mathcal NTv}{T(u-v)}$, condition (H4) holds with $\mu=\norm{T\cdot}_Z$ and $C(t)=Lt^{1+\theta}$; if $T$ extends to a bounded operator from $H$ to $Z$, as for nonlocal reaction terms, then (H4$_H$) holds with $D(s)=L\norm T_{H\to Z}^{1+\theta}s^{1+\theta}$. A sign condition with an additional term $-c_4\abs{u}^2$ reduces to (H1) if $p>2$, or if $p=2$ and $c_4<\alpha\lambda_1$, where $\lambda_1=\inf\norm{u}^2/\abs{u}^2$.

\begin{definition}\label{def:sol}
Let $I\subset\R$ be an interval. A \emph{weak solution} of \eqref{eq:incl} on $I$ is a function $u\in L^p_{loc}(I;V)$ with $u'\in L^{p'}_{loc}(I;V^*)$ for which there is a measurable $\xi\colon I\to V^*$ with $\xi(t)\in A(u(t))$ and $u'(t)+\xi(t)=f$ for a.e.\ $t\in I$. A \emph{bounded complete trajectory} is a weak solution on $\R$ that is bounded in $H$. We denote by $\cK$ the set of all bounded complete trajectories and put $\cA=\{u(0):u\in\cK\}$.
\end{definition}

Recall \cite[Ch.~IV]{GGZ74} that a weak solution is continuous with values in $H$, that $t\mapsto\abs{u(t)}^2$ is locally absolutely continuous, and that $\frac{\dd}{\dd t}\abs{u}^2=2\ip{u'}{u}$ a.e.; the same applies to differences of solutions. The family $\cK$ is translation invariant. Existence of weak solutions for every initial datum in $H$ and of a compact global attractor of the multivalued semiflow of all weak solutions was proved in \cite{Kas11,ZKKVZ12} under (H1), (H2) and a pseudomonotonicity condition on $A$ (implied by semibounded variation and radial semicontinuity), and in \cite{CV02,KKV14a,KKV14b} for reaction--diffusion systems.

\begin{lemma}[A priori bounds]\label{lem:apriori}
Assume \textup{(H1)}, \textup{(H2)}. Let $\varkappa>0$ be such that $\norm{u}^p\ge\varkappa\abs{u}^p$ on $V$, and $M=2c_0+\frac{2}{p'}(\frac{2}{\alpha p})^{p'/p}\norm{f}_{V^*}^{p'}$. Every weak solution on $[s,t]$ satisfies
\begin{equation}\label{eq:energy1}
\abs{u(t)}^2+\alpha\int_s^t\norm{u}^p\dd\tau\le\abs{u(s)}^2+M(t-s),
\end{equation}
and every $u\in\cK$ satisfies, for all $t\in\R$ and $T>0$,
\begin{equation}\label{eq:energy2}
\begin{gathered}
\abs{u(t)}^2\le R_0^2:=1+\frac{M}{\alpha\varkappa},\qquad
\alpha\int_t^{t+T}\norm{u}^p\dd\tau\le R_0^2+MT,\\
\int_t^{t+T}\norm{u'}_{V^*}^{p'}\dd\tau\le C(1+T),
\end{gathered}
\end{equation}
where $C$ depends only on $\alpha,c_0,c_1,c_2,p,\varkappa,\norm f_{V^*}$. In particular $\diam\cA\le 2R_0$.
\end{lemma}

\begin{proof}
By (H1) and Young's inequality, $\frac12\frac{\dd}{\dd t}\abs u^2+\alpha\norm u^p\le c_0+\ip fu\le c_0+\frac\alpha2\norm u^p+\frac M2-c_0$, which is \eqref{eq:energy1} in differential form: $\frac{\dd}{\dd t}\abs u^2+\alpha\norm u^p\le M$. Since $\norm u^p\ge\varkappa\abs u^p\ge\varkappa(\abs u^2-1)$, the function $y=\abs u^2$ satisfies $y'+\alpha\varkappa y\le M+\alpha\varkappa$, and letting the initial time tend to $-\infty$ along a bounded trajectory gives the first bound in \eqref{eq:energy2}. The second follows from \eqref{eq:energy1}, the third from $u'=f-\xi$ and (H2).
\end{proof}

\begin{lemma}[Difference inequality]\label{lem:diff}
Assume \textup{(H4$_H$)}. Let $u_i$ be weak solutions on $I$ of $u_i'+A(u_i)\ni f_i$, $f_i\in L^{p'}_{loc}(I;V^*)$, $i=1,2$, and $w=u_1-u_2$, $y=\abs w^2$. Then $y$ is locally absolutely continuous and, a.e.\ on $I$,
\begin{equation}\label{eq:diff}
\tfrac12y'+a\norm{w}^p\le D(\sqrt y)+\ip{f_1-f_2}{w}.
\end{equation}
\end{lemma}

\begin{proof}
$w'=(f_1-f_2)-(\xi_1-\xi_2)$ with $\xi_i(t)\in A(u_i(t))$; pair with $w$ and use (H4$_H$).
\end{proof}

The next statement identifies $\cA$ with the global attractor. It is the only place where concatenation of solutions is used.

\begin{proposition}\label{prop:attr}
Assume \textup{(H1)}, and let $G(t,x)=\{u(t):\ u$ is a weak solution of \eqref{eq:incl} on $[0,\infty)$, $u(0)=x\}$ be the multivalued semiflow of all weak solutions. If $G$ has a global attractor $\mathfrak A$ in the sense of \cite{MV98}, that is, a compact set which attracts every bounded subset of $H$ and is negatively semi-invariant, $\mathfrak A\subset G(t,\mathfrak A)$ for all $t\ge0$, then $\mathfrak A=\cA$.
\end{proposition}

\begin{proof}
If $u\in\cK$, then $u(0)\in G(t,\{u(s):s\in\R\})$ for all $t\ge0$. The bounded set $\{u(s):s\in\R\}$ is attracted by the closed set $\mathfrak A$, hence $u(0)\in\mathfrak A$. Conversely, let $x\in\mathfrak A$. Negative semi-invariance yields points $x_{-k}\in\mathfrak A$, $x_0=x$, and weak solutions $v_k$ on $[0,\infty)$ with $v_k(0)=x_{-k}$, $v_k(1)=x_{-k+1}$, $k\ge1$. The function equal to $v_k(\cdot+k)$ on $[-k,-k+1]$ and to $v_1(\cdot+1)$ on $[0,\infty)$ is a weak solution on $\R$, because the pieces agree at the junctions, so that its derivative is the piecewise one. It is bounded in $H$ on $(-\infty,0]$ by \eqref{eq:energy1} and the boundedness of $\mathfrak A$, and on $[0,\infty)$ by the dissipativity estimate in the proof of Lemma~\ref{lem:apriori}; both use only \textup{(H1)}.
\end{proof}

None of the estimates below depends on Proposition~\ref{prop:attr} or on the existence results quoted above: Sections~\ref{sec:cover}--\ref{sec:det} deal with arbitrary families of trajectories.

\subsection{Structure of the defect inequality}\label{ss:structure}
Two elementary facts explain the role of the exponents in \textup{(H4$_H$)}. The quadratic scale is critical: a defect $o(s^2)$ disappears, and a defect of order higher than $s^p$ makes the dynamics trivial (Propositions~\ref{prop:subdivision} and~\ref{prop:super}). A defect measured by a compact seminorm can be converted into a defect measured in $H$, but in general without a rate (Proposition~\ref{prop:Dstar}).

\begin{proposition}\label{prop:subdivision}
Let $\mathcal C\subset V$ be convex and suppose that \textup{(H4$_H$)} holds for all $u,v\in\mathcal C$. Then for every $n\in\N$ and all $u,v\in\mathcal C$, $\xi\in A(u)$, $\eta\in A(v)$,
\begin{equation}\label{eq:subdiv}
\ip{\xi-\eta}{u-v}\ \ge\ a\,n^{2-p}\norm{u-v}^p-n^2D\bigl(\abs{u-v}/n\bigr).
\end{equation}
Consequently:
\begin{enumerate}[label=\textup{(\alph*)}]
\item if $D(s)=o(s^2)$ as $s\downarrow0$, then $A$ is monotone on $\mathcal C$, and if moreover $p=2$ then $\ip{\xi-\eta}{u-v}\ge a\norm{u-v}^2$;
\item an inequality $\ip{\xi-\eta}{u-v}\ge a\norm{u-v}^p-K\abs{u-v}^q$ with $p<2$ and $q>p$ cannot hold on a convex set containing more than one point; this is why we assume $p\ge2$ whenever an operator is present (the abstract families of Section~\ref{sec:cover} are allowed to have any $p\ge1$).
\end{enumerate}
\end{proposition}

\begin{proof}
Let $w=u-v$, $x_i=v+\frac inw$, choose $\xi_i\in A(x_i)$ for $0<i<n$ and put $\xi_0=\eta$, $\xi_n=\xi$. Then $\ip{\xi_{i+1}-\xi_i}{w/n}\ge an^{-p}\norm w^p-D(\abs w/n)$, and summation over $i=0,\dots,n-1$ gives $\frac1n\ip{\xi-\eta}{w}\ge n\,(an^{-p}\norm w^p-D(\abs w/n))$. For (a) let $n\to\infty$. For (b), the right-hand side of \eqref{eq:subdiv} equals $n^{2-p}(a\norm w^p-Kn^{p-q}\abs w^q)\to\infty$ if $w\ne0$.
\end{proof}

Thus for $p=2$ a defect $o(s^2)$ self-improves to no defect at all, and then $\cA$ contains at most one point: by \eqref{eq:diff}, $y'+2a\lambda_1y\le0$ for any two elements of $\cK$, so $y\equiv0$. For $D(s)=Ks^q$ with $q\le2$ the right-hand side of \eqref{eq:subdiv} is largest at $n=1$, so no improvement is possible. For defects of order higher than $p$ the subdivision argument gives uniform monotonicity on bounded sets:

\begin{proposition}\label{prop:super}
Assume \textup{(H4$_H$)} with $p\ge2$ and $D(s)\le Ks^q$ for $0\le s\le s_0$, where $q>p$. Let $\varkappa>0$ be such that $\norm w^p\ge\varkappa\abs w^p$ on $V$, and $s_1=\min\{s_0,(a\varkappa/(2K))^{1/(q-p)}\}$. Then for all $u\ne v$ in $V$, $\xi\in A(u)$, $\eta\in A(v)$,
\begin{equation}\label{eq:super}
\ip{\xi-\eta}{u-v}\ \ge\ \tfrac a2\,n^{2-p}\norm{u-v}^p,\qquad n=\lceil\abs{u-v}/s_1\rceil .
\end{equation}
Consequently $\cK$ contains at most one element, and $\cA$ is either empty or consists of a single equilibrium.
\end{proposition}

\begin{proof}
Let $w=u-v$ and apply \eqref{eq:subdiv} with the stated $n\ge1$. Since $\abs w/n\le s_1\le s_0$,
\[
\begin{aligned}
n^2D(\abs w/n)&\le Kn^{2-q}\abs w^q=Kn^{2-p}\abs w^p(\abs w/n)^{q-p}\\
&\le Ks_1^{q-p}\,n^{2-p}\abs w^p\le\tfrac a2\,n^{2-p}\norm w^p ,
\end{aligned}
\]
which gives \eqref{eq:super}. Let $u,v\in\cK$, $y=\abs{u-v}^2\le Y^2$ on $\R$, and $n_0=\lceil Y/s_1\rceil$. As $p\ge2$, \eqref{eq:super} yields $\frac12y'\le-\frac a2n_0^{2-p}\norm{u-v}^p$, hence $y'\le-c\,y^{p/2}$ a.e.\ on $\R$ with $c=a\varkappa n_0^{2-p}$. If $y(t_0)>0$, then $y\ge y(t_0)$ on $(-\infty,t_0]$; for $p=2$ this gives $y(t)\ge y(t_0)e^{c(t_0-t)}$, which contradicts the boundedness of $y$, and for $p>2$ it gives $0<y(t)^{1-p/2}\le y(t_0)^{1-p/2}-c(\frac p2-1)(t_0-t)$, which is impossible for large $t_0-t$. Hence $u=v$. Finally, the only element of $\cK$ coincides with its translates and is therefore constant.
\end{proof}

We turn to defects measured by a compact seminorm; the conversion to the norm of $H$ costs half of the coercive term.

\begin{proposition}\label{prop:Dstar}
Let $\mu$ be a compact seminorm on $V$ and let $C$ be continuous, nondecreasing, $C(0)=0$, $C(t)\le c_3(1+t^p)$. Define
\[
D_*(s)=\sup\Bigl\{\bigl(C(\mu(w))-\tfrac a2\norm{w}^p\bigr)_+:\ w\in V,\ \abs w\le s\Bigr\},\qquad s\ge0 .
\]
Then $D_*$ is finite, nondecreasing, $D_*(s)\to0$ as $s\downarrow0$, and \textup{(H4)} implies \textup{(H4$_H$)} with $a/2$ and $D_*$ in place of $a$ and $D$. Moreover, if the seminorm satisfies $\mu(w)\le M_\mu\norm{w}^\vartheta\abs{w}^{1-\vartheta}$ with $0\le\vartheta<1$ and $C(t)\le Kt^q$ with $0<q$, $q\vartheta<p$, then $D_*(s)\le K's^{q_*}$ with
\[
q_*=\frac{pq(1-\vartheta)}{p-q\vartheta},
\]
where $K'$ depends only on $a,K,M_\mu,p,q,\vartheta$.
\end{proposition}

\begin{proof}
\emph{Ehrling's inequality.} For every $\eps>0$ there is $b_\eps$ with $\mu(w)\le\eps\norm w+b_\eps\abs w$ on $V$. Otherwise there are $w_n$ with $\norm{w_n}=1$ and $\mu(w_n)>\eps+n\abs{w_n}$; since $\mu$ is bounded on the unit ball, $\abs{w_n}\to0$, so $w_n\wto0$ in $V$ along a subsequence and $\mu(w_n)\to0$, a contradiction.

Choose $\eps$ with $2^{p-1}c_3\eps^p=a/4$. For $\abs w\le s$,
\[
C(\mu(w))-\tfrac a2\norm w^p\le c_3\bigl(1+2^{p-1}b_\eps^ps^p\bigr)-\tfrac a4\norm w^p ,
\]
so $D_*(s)<\infty$ and the supremum may be restricted to a ball $\norm w\le\rho_s$ with $\rho_s$ bounded for $s\le1$. If $D_*(s_n)\ge\eps_0>0$ with $s_n\downarrow0$, pick $w_n$ with $\abs{w_n}\le s_n$, $\norm{w_n}\le\rho_1$ and $C(\mu(w_n))\ge\eps_0/2$; then $w_n\wto0$ in $V$, $\mu(w_n)\to0$ and $C(\mu(w_n))\to0$, a contradiction. The implication (H4)$\Rightarrow$(H4$_H$) is the definition of $D_*$.

Finally, $C(\mu(w))\le KM_\mu^q\norm w^{q\vartheta}\abs w^{q(1-\vartheta)}\le\frac a2\norm w^p+K'\abs w^{q_*}$ by Young's inequality with exponents $p/(q\vartheta)$ and $p/(p-q\vartheta)$.
\end{proof}

If $\vartheta>0$ and $q<p$, the exponent $q_*$ is strictly smaller than $q$: the rate of a defect measured in an intermediate norm deteriorates. Proposition~\ref{prop:noseminorm} shows that for a general compact seminorm no rate holds at all.

\begin{remark}[Convergence in the energy norm]\label{rem:strong}
Integrating \eqref{eq:diff} with $f_1=f_2$ over $[\tau,T]$ gives $a\int_\tau^T\norm{u-v}^p\dd t\le\tfrac12\abs{u(\tau)-v(\tau)}^2+\int_\tau^TD(\abs{u-v})\dd t$ for any two weak solutions of \eqref{eq:incl}. Hence, if $D$ is continuous and weak solutions $u_n$ converge in $C([\tau,T];H)$ to a weak solution $u$, then $u_n\to u$ in $L^p(\tau,T;V)$; in particular, $\cK$ is compact in $L^p_{loc}(\R;V)$ whenever it is compact in $C_{loc}(\R;H)$. This does not give boundedness of $\cA$ in $V$, which requires a functional controlling $\norm{u(t)}$ along solutions; see \cite{KKV14a} for the reaction--diffusion case.
\end{remark}

\section{The covering recursion}\label{sec:cover}

This section contains the main estimate. The operator disappears: we work with a family of trajectories and the scalar inequality \eqref{eq:intro-ode}. Theorem~\ref{thm:cover} bounds $N_{r/2}(\cA)$ by $N_r(\cA)$ times a covering number of the unit ball of $V$; two variants treat a missing coercive term (Theorem~\ref{thm:oneshot}) and coefficients depending on the trajectories (Theorem~\ref{thm:integrable}).

Throughout this section $V$ is a Banach space compactly embedded in $H$, $1\le p<\infty$, $a>0$, and $D\colon[0,\infty)\to[0,\infty)$ is nondecreasing with $D(0)=0$.

\subsection{The main estimate}\label{ss:main-estimate}
We first isolate the three properties of a family of trajectories that the argument uses; the proof of Theorem~\ref{thm:cover} follows the strategy described after Theorem~\ref{thm:A}.

\begin{definition}\label{def:family}
A \emph{$(p,a,D)$-family} is a set $\cU$ of continuous functions $u\colon\R\to H$ such that
\begin{enumerate}[label=\textup{(U\arabic*)}]
\item $\cU$ is translation invariant: $u\in\cU$, $s\in\R$ imply $u(\cdot+s)\in\cU$;
\item $\cU\subset L^p_{loc}(\R;V)$ and the set $\cA=\cA(\cU)=\{u(0):u\in\cU\}$ is bounded in $H$;
\item for all $u,v\in\cU$ the function $y=\abs{u-v}^2$ is locally absolutely continuous and
\begin{equation}\label{eq:U3}
\tfrac12y'(t)+a\norm{u(t)-v(t)}_V^p\le D\bigl(\sqrt{y(t)}\bigr)\qquad\text{for a.e. }t\in\R .
\end{equation}
\end{enumerate}
\end{definition}

By Lemmas~\ref{lem:apriori} and~\ref{lem:diff}, under (H1), (H2), (H4$_H$) the set $\cK$ of bounded complete trajectories of \eqref{eq:incl} is a $(p,a,D)$-family, and so is every translation invariant subset of it.

\begin{theorem}\label{thm:cover}
Let $\cU$ be a $(p,a,D)$-family and $\cA=\cA(\cU)$. Let $r>0$ and $t>0$ satisfy
\begin{equation}\label{eq:admissible}
128\,t\,D(3r)\le r^2 .
\end{equation}
Then
\begin{equation}\label{eq:cover}
N_{r/2}(\cA)\le 2\,N_r(\cA)\,N_{\delta}(B_V;H),\qquad \delta=\frac r8\Bigl(\frac{a\,t}{6\,r^2}\Bigr)^{1/p}.
\end{equation}
In particular $\cA$ is totally bounded, and for $r_0\ge\diam\cA$, $r_0>0$, $r_j=2^{-j}r_0$ and any $t_j$ admissible for $r_j$ in the sense of \eqref{eq:admissible}, with corresponding $\delta_j$,
\begin{equation}\label{eq:iter}
\HH_{r_m}(\cA)\le\sum_{j=0}^{m-1}\bigl(\ln2+\HH_{\delta_j}(B_V;H)\bigr),\qquad m\ge1 .
\end{equation}
\end{theorem}

\begin{proof}
Fix a closed ball $\mathcal B\subset H$ of radius $r$ and let $\cA_{\mathcal B}=\{u(0):u\in\cU,\ u(-t)\in\mathcal B\}$. Let $x_1,\dots,x_n\in \cA_{\mathcal B}$ have mutual distances $>r/2$, and choose $u_i\in\cU$ with $u_i(0)=x_i$, $u_i(-t)\in\mathcal B$. We show that $n\le2N_\delta(B_V;H)$.

\emph{Step 1: separations stay comparable on $[-t,0]$.} Let $y=\abs{u_i-u_k}^2$, $i\ne k$. Then $y(-t)\le4r^2$ and $y'\le2D(\sqrt y)$. As long as $\sqrt y\le3r$ we have $y'\le2D(3r)$, so on any interval $[-t,s]$ on which $\sqrt y\le3r$,
\[
y(s)\le4r^2+2tD(3r)\le\bigl(4+\tfrac1{64}\bigr)r^2<9r^2 .
\]
By continuity $\sqrt y<3r$ on all of $[-t,0]$. Integrating $y'\le2D(3r)$ over $[s,0]$ now gives
\begin{equation}\label{eq:sep}
y(s)\ge y(0)-2tD(3r)>\tfrac{r^2}{4}-\tfrac{r^2}{64}>\tfrac{r^2}{16}\qquad(-t\le s\le0).
\end{equation}

\emph{Step 2: one time for at least half of the points.} Apply \eqref{eq:U3} to $u_i$ and $u_1$ and integrate over $[-t,0]$:
\[
a\int_{-t}^0\norm{u_i-u_1}_V^p\dd s\le\tfrac12\abs{u_i(-t)-u_1(-t)}^2+tD(3r)\le 2r^2+\tfrac{r^2}{128}<3r^2 .
\]
Summing over $i$, $\int_{-t}^0\sum_{i=1}^n\norm{u_i(s)-u_1(s)}_V^p\dd s<3nr^2/a$. Hence there is $s_*\in(-t,0)$ such that all $u_i(s_*)$ belong to $V$ and $\sum_i\norm{u_i(s_*)-u_1(s_*)}_V^p<3nr^2/(at)$. By Chebyshev's inequality the set $I_*$ of indices $i$ with
\[
\norm{u_i(s_*)-u_1(s_*)}_V\le\rho:=\Bigl(\frac{6r^2}{at}\Bigr)^{1/p}
\]
has more than $n/2$ elements.

\emph{Step 3: counting.} The points $z_i=u_i(s_*)-u_1(s_*)$, $i\in I_*$, lie in $\rho B_V$ and, by \eqref{eq:sep}, have mutual distances $>r/4$ in $H$. A closed ball of radius $r/8$ contains at most one of them, so $n/2<N_{r/8}(\rho B_V;H)=N_{r/(8\rho)}(B_V;H)$, and $r/(8\rho)=\delta$.

\emph{Step 4: covering.} By the compactness of $V\subset H$ the number $N_\delta(B_V;H)$ is finite. Hence $\cA_{\mathcal B}$ contains a maximal finite subset with mutual distances $>r/2$; it has at most $2N_\delta(B_V;H)$ points and the closed balls of radius $r/2$ about them cover $\cA_{\mathcal B}$. If $\cA$ is covered by $N_r(\cA)$ balls $\mathcal B_k$ of radius $r$, then $\cA=\bigcup_k\cA_{\mathcal B_k}$, because every $x\in\cA$ equals $u(0)$ for some $u\in\cU$ and $u(-t)\in\cA$ by translation invariance. This proves \eqref{eq:cover}. Since $N_{r_0}(\cA)=1$, induction gives \eqref{eq:iter} and the total boundedness.
\end{proof}

The best choice in \eqref{eq:admissible} is $t=r^2/(128D(3r))$, which gives
\begin{equation}\label{eq:delta}
\delta(r)=\frac18\Bigl(\frac a{768}\Bigr)^{1/p}\frac{r}{D(3r)^{1/p}} ;
\end{equation}
when $D(3r)=0$ every $t$ is admissible and $\delta$ can be taken arbitrarily large, so that $N_{r/2}(\cA)\le2N_r(\cA)$. For bookkeeping it is convenient to cap the time step: for $T\in(0,\infty]$,
\begin{equation}\label{eq:deltaT}
\begin{gathered}
t=\frac{1}{128\,\Xi_T(r)},\qquad \Xi_T(r)=\frac1T+\frac{D(3r)}{r^2},\\
\delta_T(r)=\frac18\Bigl(\frac{a}{768}\Bigr)^{1/p}r^{1-2/p}\,\Xi_T(r)^{-1/p}.
\end{gathered}
\end{equation}

\begin{remark}[What the argument avoids]\label{rem:compare-method}
(i) The time $s_*$ depends on the finite packing, and no measurable selection over $\cA$ is needed. Asking for a $V$-bound for \emph{all} $n$ differences at a common time would cost a factor $n$ in $\rho^p$ and destroy the recursion; a positive fraction costs the factor $2$ in \eqref{eq:cover}.

(ii) In the method of $\ell$-trajectories \cite{MP02,FP10} and in the quasi-stability method \cite{CL08,Chu15} one lifts the dynamics to a space of trajectory pieces and needs compactness of the lifted differences; this requires a bound for $(u-v)'$ in some dual norm by a Lipschitz function of $u-v$, i.e.\ a Lipschitz property of $A$. Here time enters only through the mean value theorem in Step~2.

(iii) The step $t\simeq r^2/D(3r)$ is the time during which the defect cannot change a separation of size $r$ by more than a fixed factor. For $D(s)=Ks^q$ it equals $cr^{2-q}$: short for $q<2$, independent of the scale for $q=2$ (the classical situation), and arbitrarily long for $q>2$.
\end{remark}

\begin{remark}[Nonautonomous problems]\label{rem:nonaut}
Translation invariance is used only in Step~4. Let $\cU$ be any family of continuous functions $\R\to H$ in $L^p_{loc}(\R;V)$ satisfying \textup{(U3)}, with uniformly bounded sections $\cK(\tau)=\{u(\tau):u\in\cU\}$, $\tau\in\R$. The same proof gives $N_{r/2}(\cK(\tau))\le2N_r(\cK(\tau-t))N_\delta(B_V;H)$, hence $\bar N_r:=\sup_\tau N_r(\cK(\tau))$ satisfies $\bar N_{r/2}\le2\bar N_rN_\delta(B_V;H)$. Thus all results of Sections~\ref{sec:rates} and~\ref{sec:det} hold, uniformly in time, for the kernel sections of nonautonomous inclusions $u'+A(t,u)\ni f(t)$ whose operators satisfy \textup{(H4$_H$)} with $a$ and $D$ independent of $t$.
\end{remark}

\subsection{Without a coercive term on differences}\label{ss:oneshot}
If only \textup{(H3)} is available, the coercive term in \eqref{eq:U3} has to be replaced by the a priori bound for single trajectories. The recursion then degenerates to a one-shot estimate, which is nevertheless optimal for monotone operators (Proposition~\ref{prop:ball}).

\begin{theorem}\label{thm:oneshot}
Let $\cU$ satisfy \textup{(U1)}, \textup{(U2)} and, instead of \textup{(U3)}: for all $u,v\in\cU$, $y=\abs{u-v}^2$ is locally absolutely continuous with $y'\le2D(\sqrt y)$ a.e., and
\[
\mathsf I:=\sup_{u\in\cU}\int_{-1}^0\norm{u(s)}_V^p\dd s<\infty .
\]
Then for every $r>0$ and every $t\in(0,1]$ with $4tD(r)\le r^2$,
\begin{equation}\label{eq:oneshot}
N_r(\cA)\le M_r(\cA)\le2\,N_{\delta}(B_V;H),\qquad\delta=\frac r4\Bigl(\frac{t}{2\mathsf I}\Bigr)^{1/p}.
\end{equation}
\end{theorem}

\begin{proof}
Let $u_1,\dots,u_n\in\cU$ with $\abs{u_i(0)-u_k(0)}>r$ for $i\ne k$. If $y=\abs{u_i-u_k}^2$ satisfied $y(s)\le r^2/4$ for some $s\in[-t,0]$, let $s_1\in(s,0]$ be the first time after $s$ with $y(s_1)=r^2$; on $[s,s_1]$ we have $\sqrt y\le r$, hence $\frac34r^2\le y(s_1)-y(s)\le2tD(r)\le r^2/2$, which is impossible. So all separations exceed $r/2$ on $[-t,0]$. Since $\int_{-t}^0\sum_i\norm{u_i}_V^p\le n\mathsf I$, there is $s_*\in(-t,0)$ with $\sum_i\norm{u_i(s_*)}_V^p\le n\mathsf I/t$, and more than $n/2$ of the points $u_i(s_*)$ lie in $\rho B_V$, $\rho=(2\mathsf I/t)^{1/p}$. A closed ball of radius $r/4$ contains at most one of them, so $n/2<N_{r/(4\rho)}(B_V;H)$.
\end{proof}

By Lemma~\ref{lem:apriori}, under (H1), (H2) and (H3) with $\mu=\abs{\cdot}$ the family $\cK$ satisfies the hypotheses with $\mathsf I=(R_0^2+M)/\alpha$. If $D(s)\le Ks^q$ near zero with $q<2$ and $\HH_\rho(B_V;H)\lesssim\rho^{-d_V}$, the choice $t\simeq r^{2-q}$ gives $\HH_r(\cA)=O(r^{-d_V(1+(2-q)/p)})$.

\subsection{Coefficients depending on the trajectories}\label{ss:Rdep}
In the classical definition \eqref{eq:sbv} the modulus $C_R$ depends on a radius $R$ measured in $V$, whereas by Lemma~\ref{lem:apriori} trajectories are bounded in $V$ only in the mean. Three situations must be distinguished.

\smallskip\noindent\emph{Radius in $H$.} If \textup{(H4$_H$)} holds with $D=D_R$ for $\abs u,\abs v\le R$, nothing changes: all elements of $\cK$ stay in the ball of radius $R_0$, and $D=D_{R_0}$.

\smallskip\noindent\emph{Radius in $V$, polynomial dependence.} Then \eqref{eq:U3} holds with a coefficient depending on time through $\norm{u(t)}_V$, $\norm{v(t)}_V$, which is controlled in $L^1_{loc}$. In the quadratic case this is harmless:

\begin{theorem}\label{thm:integrable}
Let $\cU$ satisfy \textup{(U1)}, \textup{(U2)} with $p=2$ and suppose that for all $u,v\in\cU$ the function $y=\abs{u-v}^2$ is locally absolutely continuous and
\[
\tfrac12y'+a\norm{u-v}_V^2\le g_{u,v}(t)\,y\quad\text{a.e. on }\R,
\]
with measurable, locally integrable $g_{u,v}\ge0$ such that $\int_I g_{u,v}\dd t\le\Gamma$ for all intervals $I$ of some length $\tau>0$ and all pairs. Then
\[
N_{r/2}(\cA)\le2N_r(\cA)\,N_{\delta_\Gamma}(B_V;H)\ \ (r>0),\qquad \delta_\Gamma=\frac{e^{-\Gamma}}{4}\Bigl(\frac{a\tau}{4(1+2\Gamma e^{2\Gamma})}\Bigr)^{1/2},
\]
and consequently $\dimB\cA\le1+\HH_{\delta_\Gamma}(B_V;H)/\ln2<\infty$.
\end{theorem}

\begin{proof}
Repeat the proof of Theorem~\ref{thm:cover} with $t=\tau$. By Gronwall's inequality, $y(s)\le4r^2e^{2\Gamma}$ and $y(s)\ge y(0)e^{-2\Gamma}>r^2e^{-2\Gamma}/4$ on $[-\tau,0]$, and $a\int_{-\tau}^0\norm{u_i-u_1}_V^2\le2r^2+4r^2\Gamma e^{2\Gamma}$. Thus more than half of the differences at a suitable time lie in $\rho B_V$ with $\rho^2=4r^2(1+2\Gamma e^{2\Gamma})/(a\tau)$ and are $re^{-\Gamma}/2$-separated, whence $n/2<N_{re^{-\Gamma}/(4\rho)}(B_V;H)$.
\end{proof}

For instance, if $\ip{\xi-\eta}{u-v}\ge a\norm{u-v}^2-c(1+\norm u^2+\norm v^2)\abs{u-v}^2$ and (H1), (H2) hold with $p=2$, then $g_{u,v}=c(1+\norm u^2+\norm v^2)$ and Lemma~\ref{lem:apriori} gives $\Gamma=c(\tau+2(R_0^2+M\tau)/\alpha)$. The two-dimensional Navier--Stokes system has this structure: for $B(u)=(u\cdot\nabla)u$ in the usual space $V$ of divergence-free fields one has $\ip{B(u)-B(v)}{u-v}=b(u-v,u,u-v)$ with the trilinear form $b(u,v,w)=\int(u\cdot\nabla)v\cdot w\dd x$, and Ladyzhenskaya's inequality yields $g_{u,v}=c\norm{u}^2/a$ with $a/2$ in place of $a$. Thus the finite dimensionality of its attractor follows from the energy inequality for differences alone, without linearization (the resulting bound is, of course, far from the sharp one of \cite{CFT85}).

For subquadratic defects an integrable coefficient costs a power:

\begin{proposition}\label{prop:integrable-sub}
Let $p=2$ and suppose \eqref{eq:U3} is replaced by $\tfrac12y'+a\norm{u-v}_V^2\le g_{u,v}(t)\,y^{q/2}$ with $0<q<2$ and $\int_Ig_{u,v}\le\Gamma\abs I^\iota$ for all intervals of length $\abs I\le1$, uniformly in the pair, where $0<\iota\le1$. Then \eqref{eq:cover} holds with $t=\min\{1,(r^{2-q}/(128\cdot3^q\Gamma))^{1/\iota}\}$. In particular, if $\HH_\rho(B_V;H)\le c_V\rho^{-d_V}$, then $\HH_\eps(\cA)=O(\eps^{-d_V(2-q)/(2\iota)})$.
\end{proposition}

\begin{proof}
As long as $\sqrt y\le3r$ on a subinterval of $[-t,0]$, the integral of the right-hand side over it is at most $\Gamma t^\iota(3r)^q\le r^2/128$; this is the only property of $D$ used in the proof of Theorem~\ref{thm:cover}. Then $\delta\simeq t^{1/2}\simeq r^{(2-q)/(2\iota)}$ and the sum \eqref{eq:iter} is geometric.
\end{proof}

A coefficient $g_{u,v}\le c(1+\norm u_V^\varrho+\norm v_V^\varrho)$ with $0<\varrho<2$ gives $\iota=1-\varrho/2$ by H\"older's inequality. For $\varrho=2$ the bound \eqref{eq:energy2} supplies no power of the length of the interval and the method gives nothing when $q<2$; whether this is a genuine obstruction is open (Section~\ref{sec:concl}).

\smallskip\noindent\emph{Radius in $V$, arbitrary dependence.} Then one needs a pointwise bound $\sup_{u\in\cK}\norm{u(t)}_V\le R_V$; this is an additional regularity property which does not follow from (H1)--(H4) and has to be proved separately, e.g.\ from a gradient structure as in \cite{KKV14a}, or as in Lemma~\ref{lem:Linfty} below.

\section{Upper entropy bounds}\label{sec:rates}

We iterate the recursion \eqref{eq:cover}. In a spectral space the entropy of $B_V$ is explicit, and Theorem~\ref{thm:spectral} gives the rates of Theorem~\ref{thm:A}\textup{(b)}; Theorem~\ref{thm:banach} treats Banach spaces and general exponents. All statements concern arbitrary $(p,a,D)$-families.

\subsection{Spectral spaces}\label{ss:spectral}
The unit ball of a spectral space is an ellipsoid, whose entropy is estimated by a volume argument.

\begin{lemma}\label{lem:ellipsoid}
Let $V$ be spectral. For every $\rho>0$,
\[
\HH_\rho(B_V;H)\le\sum_{j:\ \lambda_j<4\rho^{-2}}\ln\frac{6}{\rho\lambda_j^{1/2}} ,
\]
and under \eqref{eq:weyl}, $\HH_\rho(B_V;H)\le\frac{6^d}{d}\,c_\lambda^{-d/2}\rho^{-d}$.
\end{lemma}

\begin{proof}
The semi-axes of the ellipsoid $B_V$ are $\lambda_j^{-1/2}$. Let $n$ be the number of $j$ with $\lambda_j^{-1/2}>\rho/2$. Then $\abs{Q_nx}\le\rho/2$ for $x\in B_V$. If $n=0$ we are done. Otherwise take a maximal $\rho/2$-separated subset of the $n$-dimensional ellipsoid $\mathbb E_n=P_nB_V$. The balls of radius $\rho/4$ about its points are disjoint and contained in $\mathbb E_n+\frac\rho4\mathbb B_n\subset\frac32\mathbb E_n$, where $\mathbb B_n$ is the unit ball of $P_nH$, because $\frac\rho2\mathbb B_n\subset\mathbb E_n$. Comparing volumes, the subset has at most $\prod_{j\le n}(6\lambda_j^{-1/2}/\rho)$ points; the balls of radius $\rho/2$ about them cover $\mathbb E_n$, and the balls of radius $\rho/\sqrt2$ cover $B_V$. Under \eqref{eq:weyl}, with $Y=(6c_\lambda^{-1/2}/\rho)^d$,
\[
\sum_{j\le n}\ln\frac{6}{\rho\lambda_j^{1/2}}\le\frac1d\sum_{j\le n}\ln\frac Yj\le\frac nd\Bigl(1+\ln\frac Yn\Bigr)\le\frac Yd ,
\]
since $\ln n!\ge n\ln n-n$ and $x(1+\ln(Y/x))\le Y$ for $x>0$.
\end{proof}

\begin{theorem}\label{thm:spectral}
Let $V$ be spectral with \eqref{eq:weyl}, and let $\cU$ be a $(2,a,D)$-family with $\cA=\cA(\cU)$, $r_0\ge\diam\cA$, $r_j=2^{-j}r_0$. Then for every $T\in(0,\infty]$ and $m\ge1$,
\begin{equation}\label{eq:spectral-sum}
\HH_{r_m}(\cA)\le\sum_{j=0}^{m-1}\Bigl[\ln2+C_d\Bigl(\frac{\Xi_T(r_j)}{ac_\lambda}\Bigr)^{d/2}\Bigr],\qquad C_d=\frac{(48\sqrt{768})^d}{d},
\end{equation}
where $\Xi_T(r)=1/T+D(3r)/r^2$ as in \eqref{eq:deltaT}. Consequently, as $\eps\downarrow0$:
\begin{enumerate}[label=\textup{(\roman*)}]
\item if $D(s)=o(s)$ as $s\downarrow0$, then $\HH_\eps(\cA)=o(\eps^{-d/2})$;
\item if $D(s)\le Ks^q$ for $0\le s\le s_0$ with $0<q<2$, then, with $\mathsf d_q=d(2-q)/2$,
\[
\limsup_{\eps\downarrow0}\eps^{\mathsf d_q}\,\HH_\eps(\cA)\le\frac{2^{\mathsf d_q}}{2^{\mathsf d_q}-1}\,C_d\Bigl(\frac{3^qK}{ac_\lambda}\Bigr)^{d/2};
\]
\item if $D(s)\le Ks^2$ for $0\le s\le s_0$, then $\dimB\cA\le1+C_d'\Bigl(\dfrac{K}{ac_\lambda}\Bigr)^{d/2}$ with $C_d'=9^{d/2}C_d/\ln2$;
\item let $\mathrm L(s)=\ln(e/s)$ and $\sigma>0$; for moduli with logarithmic factors near zero,
\begin{align*}
D(s)\le Ks\,\mathrm L(s)^{-\sigma}\ &\Longrightarrow\ \HH_\eps(\cA)=O\bigl(\eps^{-d/2}\,\mathrm L(\eps)^{-\sigma d/2}\bigr),\\
D(s)\le Ks^q\,\mathrm L(s)^{\pm\sigma},\ 0<q<2\ &\Longrightarrow\ \HH_\eps(\cA)=O\bigl(\eps^{-d(2-q)/2}\,\mathrm L(\eps)^{\pm\sigma d/2}\bigr),\\
D(s)\le Ks^2\,\mathrm L(s)^{\sigma}\ &\Longrightarrow\ \HH_\eps(\cA)=O\bigl(\mathrm L(\eps)^{1+\sigma d/2}\bigr).
\end{align*}
\end{enumerate}
\end{theorem}

\begin{proof}
Insert Lemma~\ref{lem:ellipsoid} with $\rho=\delta_T(r_j)=\frac18(a/768)^{1/2}\Xi_T(r_j)^{-1/2}$ from \eqref{eq:deltaT} into \eqref{eq:iter}. In the remaining assertions take $T=\infty$ and note that $\HH_\eps\le\HH_{r_m}$ and $r_m^{-1}<2\eps^{-1}$ if $r_m\le\eps<r_{m-1}$; the finitely many scales with $3r_j>s_0$ contribute a constant.

(i) Given $\eta>0$, $D(3r)\le3\eta r$ for small $r$, so for $j\ge j_\eta$ the $j$-th term is at most
$\ln2+C_d(3\eta/(ac_\lambda))^{d/2}r_j^{-d/2}$.
Summing the geometric series we get $\limsup_m r_m^{d/2}\HH_{r_m}(\cA)\le C\eta^{d/2}$, and $\eta$ is arbitrary.

(ii) Here $\Xi_\infty(r)\le3^qKr^{q-2}$ and $\sum_{j<m}r_j^{-\mathsf d_q}\le r_m^{-\mathsf d_q}/(2^{\mathsf d_q}-1)$; the terms $m\ln2=O(\ln(1/r_m))$ are of lower order.

(iii) $\Xi_\infty\le9K$, so each term is bounded by $\ln2+C_d(9K/(ac_\lambda))^{d/2}$; divide by $\ln(1/r_m)=m\ln2+O(1)$.

(iv) In the first two cases the ratio of consecutive terms tends to a number $>1$, so the sum is comparable to its last term; in the third the $j$-th term is $O(j^{\sigma d/2})$.
\end{proof}

\subsection{Banach spaces and general exponents}\label{ss:banach}
Only the entropy of $B_V$ in $H$ enters the recursion, so a Hilbert structure of $V$ is not needed.

\begin{theorem}\label{thm:banach}
Let $V$ be a Banach space compactly embedded in $H$ with $\HH_\rho(B_V;H)\le c_V\rho^{-d_V}$ for $0<\rho\le\rho_0$, let $\cU$ be a $(p,a,D)$-family, $1\le p<\infty$, and suppose $D(s)\le Ks^q$ for $0\le s\le s_0$.
\begin{enumerate}[label=\textup{(\roman*)}]
\item If $0<q<p$, then $\HH_\eps(\cA)=O\bigl(\eps^{-d_V(1-q/p)}\bigr)$.
\item If $q=p$, then $\dimB\cA\le1+\HH_{\delta_0}(B_V;H)/\ln2$ with $\delta_0=\frac18\bigl(a/(768\cdot3^pK)\bigr)^{1/p}$.
\item If $q>p$, then $N_{r/2}(\cA)\le2N_r(\cA)$ for all small $r$ and $\dimB\cA\le1$.
\end{enumerate}
\end{theorem}

\begin{proof}
By \eqref{eq:delta}, $\delta(r)\ge\frac18(a/(768\cdot3^qK))^{1/p}r^{1-q/p}$ for $3r\le s_0$. In (i) the sum \eqref{eq:iter} is geometric with ratio $2^{d_V(1-q/p)}$; in (ii) $\delta$ is constant; in (iii) $\delta(r)\to\infty$ and $N_\delta(B_V;H)=1$ as soon as $\delta\ge\sup_{x\in B_V}\abs x$.
\end{proof}

For the Sobolev space $V=W^{1,p}_0(\Omega)$, $\Omega\subset\R^N$ bounded, $p\ge2$, $H=L^2(\Omega)$, one has $d_V=N$ \cite{ET96}. Since the $p$-Laplacian satisfies $\ip{-\Delta_pu+\Delta_pv}{u-v}\ge a_p\norm{u-v}^p_{W^{1,p}_0}$ for $p\ge2$, Theorem~\ref{thm:banach} with $q=2<p$ gives $\HH_\eps(\cA)=O(\eps^{-N(p-2)/p})$ for every translation invariant, $H$-bounded family of complete solutions of $u_t-\Delta_pu+g(u)\ni h$ with a one-sided Lipschitz (possibly multivalued) $g$, provided the solution class is such that differences are admissible test functions. Thus polynomial entropy is the natural regime for the $p$-Laplacian even for Lipschitz perturbations; compare the infinite-dimensional attractors constructed in \cite{EO07,EO11} (we have not compared the exponents). Part (iii) concerns abstract families; for families generated by an operator satisfying \textup{(H4$_H$)} with $q>p$ the attractor is trivial by Proposition~\ref{prop:super}.

\subsection{Two remarks}\label{ss:remarks}
The following remarks put the upper bounds into perspective.

\begin{remark}[Comparison with bounds obtained from regularity]\label{rem:regularity}
Suppose $V$ is spectral, $f\in H$, $A=\Lambda+A_1$ and $A_1$ maps $V$ into a bounded subset of $H$. Then $\cA$ is bounded in the domain $D(\Lambda^{1-\eta})$ of the fractional power for every $\eta>0$ by the variation of constants formula, and Lemma~\ref{lem:ellipsoid}, applied to this domain, gives $\HH_\eps(\cA)=O(\eps^{-d/(2-2\eta)})$. Theorem~\ref{thm:spectral} improves this to $o(\eps^{-d/2})$ under $D(s)=o(s)$ and to the strictly smaller exponent $d(2-q)/2$ for power moduli with $1<q<2$. In the examples of Section~\ref{sec:sharp} the set $\cA$ is bounded in $D(\Lambda^{\beta/2})$ exactly for $\beta<2/(2-q)$, so there the regularity class predicts the same exponent up to an arbitrarily small loss. For partial differential equations this is not so: for the H\"older source of Section~\ref{sec:appl}, Lemma~\ref{lem:Linfty} gives boundedness of $\cA$ in $D(\Lambda^{\beta/2})$ for $\beta<2+\gamma$, hence by this route only exponents above $d/(2+\gamma)$, while the exponent $d(1-\gamma)/2$ of Theorem~\ref{thm:RDupper} is smaller than $d/(2+\gamma)$.
\end{remark}

\begin{remark}[Equilibria]\label{rem:equilibria}
Let $\cE=\{u\in V:\ f\in A(u)\}$ be the set of equilibria of \eqref{eq:incl}; then $\cE\subset\cA$. For $u,v\in\cE$, \textup{(H4$_H$)} gives $a\norm{u-v}^p\le D(\abs{u-v})$, hence $\cE\cap\mathcal B\subset u_0+(D(2r)/a)^{1/p}B_V$ for every ball $\mathcal B$ of radius $r$ and $u_0\in\cE\cap\mathcal B$, and
\[
N_{r/2}(\cE)\le N_r(\cE)\,N_{\delta'}(B_V;H),\qquad \delta'=\frac r2\Bigl(\frac{a}{D(2r)}\Bigr)^{1/p}.
\]
This is the recursion \eqref{eq:cover}, \eqref{eq:delta} up to constants. Thus the upper bounds for $\cA$ are of the same order as those available for the stationary set alone, although $\cA$ may be much larger than $\cE$ (Theorem~\ref{thm:single}).
\end{remark}

\section{Approximate determining functionals}\label{sec:det}

The scale function that governs the entropy also governs the number of observables needed to determine a state of $\cA$ with a prescribed accuracy. We show that the first $n$ modes are $\eps$-determining as soon as $a\lambda_{n+1}>\Phi(\eps)$, and record the robustness of this property and its extension to general functionals; the optimality of the number of functionals is proved in Proposition~\ref{prop:Nopt}.

\subsection{Determining modes}\label{ss:modes}
The definition below does not refer to a solution operator and therefore makes sense without uniqueness.

\begin{definition}\label{def:det}
Let $\cU\subset C(\R;H)\cap L^1_{loc}(\R;V)$ and $\eps\ge0$. A finite set $\cL\subset V^*$ is \emph{$\eps$-determining} for $\cU$ if for all $u,v\in\cU$
\[
\ell(u(t))=\ell(v(t))\ \text{ for all }\ell\in\cL\text{ and a.e.\ }t\le0\quad\Longrightarrow\quad\abs{u(0)-v(0)}\le\eps .
\]
We write $N(\eps)=N(\eps;\cU)$ for the least cardinality of an $\eps$-determining set. \textup{(}For $\ell\in H^*\subset V^*$ the functions $t\mapsto\ell(u(t))$ are continuous, and ``a.e.'' may be replaced by ``all''.\textup{)}
\end{definition}

For $\eps=0$ and a single-valued semigroup this is the classical notion of determining functionals \cite{FP67,CJT97,Chu98} restricted to the attractor. For $\eps>0$ the statement is of the kind ``finite-dimensional up to a small parameter'' \cite{GKP16}. Being $\eps$-determining for every $\eps>0$ with $N(\eps)\to\infty$ is much weaker than finite dimensionality; see Section~\ref{sec:sharp}.

\begin{theorem}\label{thm:modes}
Let $V$ be spectral, $I\subset\R$ an interval, and let $u,v\colon I\to H$ be continuous, with $u-v\in L^2_{loc}(I;V)$, $\abs{u-v}\le B$ on $I$, such that $y=\abs{u-v}^2$ is locally absolutely continuous and
\begin{equation}\label{eq:modes-hyp}
\tfrac12y'+a\norm{u-v}_V^2\le D(\sqrt y)+G(t)\qquad\text{a.e. on }I
\end{equation}
for some locally integrable $G\ge0$. Let $0<\eps\le B$,
\[
\Phi(\eps)=\sup_{\eps\le s\le B}\frac{D(s)}{s^2},
\]
and let $n\ge0$ be such that $\kappa:=a\lambda_{n+1}-\Phi(\eps)>0$. Then $z=(\abs{u-v}^2-\eps^2)_+$ satisfies, for $s\le t$ in $I$,
\begin{equation}\label{eq:stab}
z(t)\le e^{-2\kappa(t-s)}z(s)+2\int_s^te^{-2\kappa(t-\tau)}\bigl[a\lambda_{n+1}\abs{P_n(u-v)(\tau)}^2+G(\tau)\bigr]\dd\tau .
\end{equation}
\end{theorem}

\begin{proof}
Let $w=u-v$. Since $\norm w_V^2\ge\lambda_{n+1}\abs{Q_nw}^2=\lambda_{n+1}(y-\abs{P_nw}^2)$ and $D(\sqrt y)\le\Phi(\eps)y$ where $y>\eps^2$, we get on the set $\{y>\eps^2\}$
\[
\tfrac12y'\le-\kappa y+a\lambda_{n+1}\abs{P_nw}^2+G .
\]
The function $z$ is locally absolutely continuous, $z'=y'$ a.e.\ on $\{y>\eps^2\}$ and $z'=0$ a.e.\ on $\{y\le\eps^2\}$. As $y\ge z$ and $\kappa>0$, in both cases $z'+2\kappa z\le2a\lambda_{n+1}\abs{P_nw}^2+2G$, and \eqref{eq:stab} follows.
\end{proof}

\begin{corollary}\label{cor:Neps}
Let $V$ be spectral and let $\cU$ be a $(2,a,D)$-family, $B\ge\diam\cA$, $0<\eps\le B$.
\begin{enumerate}[label=\textup{(\roman*)}]
\item If $a\lambda_{n+1}>\Phi(\eps)$, the functionals $(\cdot,e_1),\dots,(\cdot,e_n)$ are $\eps$-determining. Hence
\[
\begin{gathered}
N(\eps)\le\#\{j:\ a\lambda_j\le\Phi(\eps)\},\qquad\text{and}\\
N(\eps)\le\mathfrak N(\eps):=\Bigl(\frac{\Phi(\eps)}{ac_\lambda}\Bigr)^{d/2}\quad\text{under \eqref{eq:weyl}.}
\end{gathered}
\]
\item If $D(s)=o(s)$ then $N(\eps)=o(\eps^{-d/2})$; if $D(s)\le Ks^q$ near zero, $0<q<2$, then $N(\eps)\le(K/(ac_\lambda))^{d/2}\eps^{-d(2-q)/2}$ for small $\eps$; if $D(s)\le Ks^2$ on $[0,B]$ then the first $n$ modes with $a\lambda_{n+1}>K$ are determining in the classical sense \textup{(}$\eps=0$\textup{)}.
\item \textup{(Asymptotic version.)} If $u,v$ and $n$ are as in Theorem~\ref{thm:modes} with $I=[0,\infty)$, $G\equiv0$, and $\abs{P_n(u-v)(t)}\to0$ as $t\to\infty$, then $\limsup_{t\to\infty}\abs{u(t)-v(t)}\le\eps$.
\item \textup{(Rate independent of $\eps$.)} In the situation of Theorem~\ref{thm:modes} with $G\equiv0$, for any $\kappa_0>0$ the choice of $n$ with $a\lambda_{n+1}\ge\max\{2\Phi(\eps),\kappa_0\}$ gives $2\kappa\ge\kappa_0$ and $a\lambda_{n+1}/\kappa\le2$; thus in the estimate
\[
\begin{aligned}
\abs{u(t)-v(t)}^2\le{}& e^{-\kappa_0(t-s)}\abs{u(s)-v(s)}^2+\eps^2\\
&+K_\eps\int_s^te^{-\kappa_0(t-\tau)}\abs{P_n(u-v)(\tau)}^2\dd\tau
\end{aligned}
\]
the rate $\kappa_0$ is free, while the factor $K_\eps=2a\lambda_{n+1}\ge4\Phi(\eps)$ in front of the observed modes grows as $\eps\downarrow0$ whenever $\Phi$ is unbounded.
\end{enumerate}
\end{corollary}

\begin{proof}
(i) Apply \eqref{eq:stab} with $G=0$, $P_n(u-v)\equiv0$ on $(-\infty,0]$, and let $s\to-\infty$: $z(0)\le\lim e^{2\kappa s}B^2=0$. (ii) For $D(s)=o(s)$ and $\eta>0$ we have $\Phi(\eps)\le\max\{\eta/\eps,C_\eta\}$; for $D\le Ks^q$, $\Phi(\eps)\le\max\{K\eps^{q-2},C\}$. In the quadratic case $\Phi\le K$ for all $\eps$, so $\abs{u(0)-v(0)}\le\eps$ for every $\eps>0$. (iii) Split the integral in \eqref{eq:stab} at a time after which $\abs{P_n(u-v)}$ is small. (iv) is a restatement of \eqref{eq:stab}.
\end{proof}

The number of modes and the entropy are related as follows. By Corollary~\ref{cor:Neps} with $B=3r_0$, the quantity
\[
\mathfrak N(r)=\Bigl(\frac{\Phi(r)}{ac_\lambda}\Bigr)^{d/2},\qquad\Phi(r)=\sup_{r\le s\le3r_0}\frac{D(s)}{s^2},
\]
bounds the number of modes determining the state with accuracy $r$, and $D(3r)/r^2\le9\Phi(r)$. Since $\Phi$ is nonincreasing, \eqref{eq:spectral-sum} shows that the entropy at scale $\eps$ is at most the sum, over the dyadic scales $r\ge\eps$, of the numbers of modes needed at these scales:

\begin{corollary}\label{cor:Nlog}
Under the hypotheses of Theorem~\ref{thm:spectral}, for $0<\eps\le r_0$,
\[
\HH_\eps(\cA)\le\Bigl(\ln2+9^{d/2}C_d\,\mathfrak N(\eps)\Bigr)\Bigl(1+\log_2\frac{r_0}{\eps}\Bigr).
\]
\end{corollary}

The logarithmic factor is needed only when $\mathfrak N$ is slowly varying (as in Theorem~\ref{thm:spectral}\textup{(iii)}); for power-type moduli the sum is geometric and $\HH_\eps(\cA)=O(\mathfrak N(\eps))$.

\subsection{Robustness}\label{ss:robust}
The standard variants of the determining property follow from \eqref{eq:stab}. None of them uses uniqueness: $u$ and $v$ may be arbitrary weak solutions corresponding to different selections of $A$.

\begin{proposition}\label{prop:robust}
In the situation of Theorem~\ref{thm:modes} let $a\lambda_{n+1}\ge2\Phi(\eps)$.
\begin{enumerate}[label=\textup{(\alph*)}]
\item \textup{(Noise and finite windows.)} If $\abs{P_n(u-v)}\le\zeta$ and $G\le G_0$ on $[t-T,t]\subset I$, then
\[
\abs{u(t)-v(t)}^2\le\eps^2+e^{-2\kappa T}B^2+2\zeta^2+G_0/\kappa .
\]
\item \textup{(Perturbed forces and approximate solutions.)} If \textup{(H4$_H$)} holds with $p=2$ and $u_i'+A(u_i)\ni f_i(t)$, $i=1,2$, then \eqref{eq:modes-hyp} holds with $a/2$ in place of $a$ and $G=\norm{f_1-f_2}_{V^*}^2/(2a)$. The same applies when $f_2=f_1+e$ and $e$ is the residual of an approximate solution.
\item \textup{(Sampling in time.)} Let $0<\Delta_t\le\min\{1,T\}$. If in addition $\int_\tau^{\tau+1}\norm{(u-v)'}_{V^*}^2\dd s\le C_1^2$ for all $\tau$, and $\abs{P_n(u-v)(k\Delta_t)}\le\zeta$ for all integers $k$ with $k\Delta_t\in[t-T,t]$, then \textup{(a)} holds with $\zeta$ replaced by $\zeta+C_1(\lambda_n\Delta_t)^{1/2}$.
\end{enumerate}
\end{proposition}

\begin{proof}
(a) follows from \eqref{eq:stab} and $a\lambda_{n+1}/\kappa\le2$. (b) By Lemma~\ref{lem:diff} and $\ip{f_1-f_2}{w}\le\frac a2\norm w^2+\frac1{2a}\norm{f_1-f_2}_{V^*}^2$. (c) Since $T\ge\Delta_t$, the window $[t-T,t]$ contains a sampling time, and every $\tau\in[t-T,t]$ lies within $\Delta_t$ of a sampling time $k\Delta_t\in[t-T,t]$. Since $\abs{P_ng}\le\lambda_n^{1/2}\norm g_{V^*}$ for $g\in V^*$, we have $\abs{P_nw(\tau)-P_nw(k\Delta_t)}\le\lambda_n^{1/2}\bigl|\int_{k\Delta_t}^\tau\norm{w'}_{V^*}\dd s\bigr|\le C_1(\lambda_n\Delta_t)^{1/2}$.
\end{proof}

By \eqref{eq:energy2} with $p=2$ the bound in (c) holds for $u,v\in\cK$. With $\lambda_n\simeq\Phi(\eps)$, a mesh $\Delta_t\simeq\eps^2/\Phi(\eps)$ keeps the additional error of order $\eps$.

\subsection{General functionals}\label{ss:functionals}
The role of the modes can be played by any finite set of functionals whose completeness defect is small enough.

For a finite set $\cL\subset V^*$ let
\[
\eps_\cL=\eps_\cL(V,H)=\sup\{\abs w:\ w\in V,\ \norm w_V\le1,\ \ell(w)=0\ \text{for all }\ell\in\cL\}
\]
be its completeness defect \cite{Chu98}. For $n$ modes in a spectral space, $\eps_\cL=\lambda_{n+1}^{-1/2}$, and no set of $n$ functionals has a smaller defect; in general $\inf\{\eps_\cL:\#\cL=n\}$ is the $(n+1)$-st Gelfand number of the embedding $V\subset H$.

\begin{proposition}\label{prop:functionals}
Let $V$ be a Banach space compactly embedded in $H$, $\cU$ a $(p,a,D)$-family with $1\le p<\infty$, $B\ge\diam\cA$, $0<\eps\le B$, and let $\cL\subset V^*$ be finite with
\begin{equation}\label{eq:defect-cond}
\eps_\cL^{\,p}\,\sup_{\eps\le s\le B}\frac{D(s)}{s^p}<a .
\end{equation}
If $u,v\in\cU$ and $\ell(u(t))=\ell(v(t))$ for all $\ell\in\cL$ and a.e.\ $t\le0$, then $\abs{u(0)-v(0)}\le\eps$.
\end{proposition}

\begin{proof}
For a.e.\ $t\le0$ we have $\norm{w(t)}_V\ge\abs{w(t)}/\eps_\cL$, so by \eqref{eq:U3}, $\frac12y'\le-(a\eps_\cL^{-p}y^{p/2}-D(\sqrt y))\le-\kappa_\eps$ whenever $\eps^2\le y\le B^2$, where $\kappa_\eps=\eps^p(a\eps_\cL^{-p}-\sup_{[\eps,B]}D(s)/s^p)>0$. If $y(0)>\eps^2$, then $y>\eps^2$ on $(-\infty,0]$ (at a last time $t_1<0$ with $y(t_1)=\eps^2$ we would have $y(0)\le y(t_1)$), hence $y(t)\ge y(0)+2\kappa_\eps\abs t\to\infty$ as $t\to-\infty$, contradicting $y\le B^2$.
\end{proof}

Thus the number of $\eps$-determining functionals is governed by the Gelfand numbers of $V\subset H$ at the level $(a/\Phi_p(\eps))^{1/p}$, $\Phi_p(\eps)=\sup_{[\eps,B]}D(s)/s^p$, while the entropy is governed by the entropy numbers of the same embedding at the comparable levels $\delta(r)\simeq(a\,r^p/D(3r))^{1/p}$, $r\ge\eps$. Under \eqref{eq:defect-cond} local averages, nodal values (when $V\subset C$) and finite element functionals are admissible as in \cite{CJT97,Chu98}.

\section{Lower bounds and sharpness}\label{sec:sharp}

This section shows that neither the exponents nor the hypotheses of Sections~\ref{sec:cover}--\ref{sec:det} can be improved within the class under consideration. The examples are diagonal equations in $\ell^2$ whose attractors are Hilbert cubes; their entropy is computed directly, and the point is to verify the defect inequality with the critical exponent (Lemma~\ref{lem:endpoint}). Theorems~\ref{thm:sharp} and~\ref{thm:single} give attractors with $\HH_\eps(\cA)\asymp\eps^{-d(2-q)/2}$, the second one for an equation with a single equilibrium; Propositions~\ref{prop:ball} and~\ref{prop:noseminorm} show that the coercive term and the norm of $H$ in the defect are essential.

Throughout this section $H=\ell^2$, $d>0$, $\varsigma=2/d$, $\lambda_j=j^{\varsigma}$, and $V$ is the spectral space \eqref{eq:spectral}; thus \eqref{eq:weyl} holds with $c_\lambda=1$, and $\ip{\cdot}{\cdot}$ is the $\ell^2$ pairing. For a sequence $a_j\downarrow0$ in $\ell^2$ we consider the Hilbert cube
\[
Q=\prod_{j\ge1}[-a_j,a_j]\subset\ell^2 .
\]

\subsection{Entropy of polynomial cubes}\label{ss:cubes}
We first compute the entropy of the cubes that will serve as attractors.

\begin{lemma}\label{lem:cube}
Let $a_j=j^{-1/2-b}$ with $b>0$. There are constants $0<c_Q<C_Q$ and $\eps_0>0$ depending only on $b$ such that
\[
c_Q\,\eps^{-1/b}\le\HH_\eps(Q;\ell^2)\le C_Q\,\eps^{-1/b}\qquad(0<\eps\le\eps_0).
\]
The same holds for the product of the discs $\{x\in\R^2:\abs x\le a_j\}$ in $\ell^2(\N;\R^2)$.
\end{lemma}

\begin{proof}
\emph{Lower bound.} Fix $n$ and consider the $2^n$ points $x^\omega=\sum_{j=n+1}^{2n}\omega_ja_je_j\in Q$, $\omega=(\omega_j)_{n<j\le2n}\in\{-1,1\}^n$. A Hamming ball of radius $\lfloor n/4\rfloor$ in $\{-1,1\}^n$ contains at most $2^{nH_2(1/4)}\le(1.76)^n$ points ($H_2$ the binary entropy function), so a greedy choice produces at least $(2/1.76)^n\ge e^{n/8}$ words with mutual Hamming distances $>n/4$. The corresponding points satisfy $\abs{x^\omega-x^{\omega'}}\ge2a_{2n}(n/4)^{1/2}=2^{-1/2-b}n^{-b}$. Hence $N_\eps(Q)\ge M_{2\eps}(Q)\ge e^{n/8}$ whenever $2\eps<2^{-1/2-b}n^{-b}$.

\emph{Upper bound.} Let $N$ be the least integer with $\sum_{j>N}a_j^2\le\eps^2/4$; since $\sum_{j>N}j^{-1-2b}\le N^{-2b}/(2b)$, we have $N\le1+(2/(b\eps^2))^{1/(2b)}$. In each coordinate $j\le N$ choose a grid in $[-a_j,a_j]$ of mesh $\eps/\sqrt N$, with at most $1+2a_j\sqrt N/\eps$ points. The product grid is an $\eps/2$-net of $P_NQ$, hence, with the tail, an $\eps$-net of $Q$. As $\sqrt N/\eps\le CN^{1/2+b}$,
\[
\begin{aligned}
\HH_\eps(Q)&\le\sum_{j\le N}\ln\bigl(1+2C(N/j)^{1/2+b}\bigr)\le N\ln(1+2C)+\bigl(\tfrac12+b\bigr)\sum_{j\le N}\ln\frac Nj\\
&\le N\bigl(\ln(1+2C)+\tfrac12+b\bigr).
\end{aligned}
\]
For discs use the cube along one diameter for the lower bound and planar grids for the upper bound.
\end{proof}

\subsection{Model operators attaining the exponent}\label{ss:model}
For given $d$ and $q$ we construct operators that satisfy \textup{(H4$_H$)} with $D(s)=Ks^q$ and whose attractor is a cube with entropy of order $\eps^{-d(2-q)/2}$. The semi-axes are chosen at the endpoint of the admissible range, which Lemma~\ref{lem:endpoint} reaches without a logarithmic loss.

Fix $0<q<2$ and put
\begin{equation}\label{eq:endpoint}
b=\frac{\varsigma}{2-q}=\frac{2}{d(2-q)},\qquad a_j=j^{-1/2-b},\qquad\text{so that}\qquad \frac1b=\frac{d(2-q)}2 .
\end{equation}
This is the endpoint of the range $\sum_j\lambda_j^{2/(2-q)}a_j^2<\infty$ in which the estimate of Lemma~\ref{lem:endpoint} follows from H\"older's inequality alone. Note that $\sum_j\lambda_ja_j^2=\sum_jj^{-1-bq}<\infty$, so $Q$ is bounded in $V$; let $M_Q^2=\sum_j\lambda_ja_j^2$ and observe $\sum_{j>n}\lambda_ja_j^2\le n^{-bq}/(bq)$.

Let $\mathsf h\colon\R\to[-1,1]$ be odd, nondecreasing on $[0,\infty)$ with $\mathsf h(z)=1$ for $z\ge1$, and globally $\theta$-H\"older, $\abs{\mathsf h(z)-\mathsf h(z')}\le c_{\mathsf h}\abs{z-z'}^\theta$, for some $\theta\in(0,1)$ with $\theta>q-1$. Two choices are relevant (both with $c_{\mathsf h}=2^{1-\theta}$):
\[
\mathsf h_0(z)=\max\{-1,\min\{z,1\}\},\qquad \mathsf h_1(z)=\sgn(z)\min\{\abs z^{\theta},1\}.
\]
Define
\begin{equation}\label{eq:model}
(\mathsf B x)_j=a_j\mathsf h(x_j/a_j),\qquad \mathsf A x=\Lambda(x-\mathsf Bx),\quad\text{i.e. }(\mathsf Ax)_j=\lambda_j\bigl(x_j-a_j\mathsf h(x_j/a_j)\bigr).
\end{equation}
For $\mathsf h=\mathsf h_0$, $\mathsf B=P_Q$ is the metric projection onto $Q$ and the equation $u'+\mathsf Au=0$ is the weighted version of $u'+u-P_Qu=0$.

\begin{lemma}[Endpoint estimate]\label{lem:endpoint}
For all $x,y\in V$, with $w=x-y$,
\[
\sum_{j\ge1}\lambda_j\,\abs{(\mathsf Bx)_j-(\mathsf By)_j}\,\abs{w_j}\le\tfrac12\norm w_V^2+K\abs w^q ,
\]
where $K$ depends only on $d,q,\theta,c_{\mathsf h}$. Consequently $\mathsf A$ satisfies \textup{(H1)}, \textup{(H2)} and \textup{(H4$_H$)} with $p=2$, $a=\frac12$, $D(s)=Ks^q$:
\begin{gather*}
\ip{\mathsf Ax}{x}\ge\tfrac12\norm x_V^2-\tfrac12M_Q^2,\qquad\norm{\mathsf Ax}_{V^*}\le\norm x_V+M_Q,\\
\ip{\mathsf Ax-\mathsf Ay}{x-y}\ge\tfrac12\norm{x-y}_V^2-K\abs{x-y}^q .
\end{gather*}
\end{lemma}

\begin{proof}
Let $\rho=\abs w$ and $q_1=1+\theta\in(q,2)\cap(1,2)$. Since $\mathsf h$ is bounded by $1$ and $\theta$-H\"older,
\[
\abs{(\mathsf Bx)_j-(\mathsf By)_j}\le\min\{2a_j,\ c_{\mathsf h}a_j^{1-\theta}\abs{w_j}^{\theta}\}.
\]
\emph{Low modes.} For $n\ge1$, H\"older's inequality with exponents $2/(2-q_1)$ and $2/q_1$ gives
\[
\sum_{j\le n}c_{\mathsf h}\lambda_ja_j^{2-q_1}\abs{w_j}^{q_1}\le c_{\mathsf h}\Bigl(\sum_{j\le n}\lambda_j^{2/(2-q_1)}a_j^2\Bigr)^{(2-q_1)/2}\rho^{q_1}\le C\,n^{b(q_1-q)}\rho^{q_1},
\]
because $\lambda_j^{2/(2-q_1)}a_j^2=j^{-1+2\varsigma/(2-q_1)-2b}$ and $2\varsigma/(2-q_1)-2b=2b(q_1-q)/(2-q_1)>0$. \emph{High modes.} By Young's inequality,
\[
\sum_{j>n}2\lambda_ja_j\abs{w_j}\le\sum_{j>n}\bigl(\tfrac12\lambda_jw_j^2+2\lambda_ja_j^2\bigr)\le\tfrac12\norm w_V^2+\tfrac{2}{bq}n^{-bq}.
\]
If $\rho\le1$ choose $n=\lceil\rho^{-1/b}\rceil$; then $n^{-bq}\le\rho^q$ and $n^{b(q_1-q)}\rho^{q_1}\le2^{b(q_1-q)}\rho^q$. If $\rho>1$ use the high-mode estimate for all $j$ (with $n=0$ and $2M_Q^2\le2M_Q^2\rho^q$). The three inequalities for $\mathsf A$ follow from $\ip{\mathsf Ax-\mathsf Ay}{w}=\norm w_V^2-\sum_j\lambda_j((\mathsf Bx)_j-(\mathsf By)_j)w_j$, from $\mathsf Bx\in Q$, $\norm{\mathsf Bx}_V\le M_Q$, and from $\norm{\Lambda z}_{V^*}=\norm z_V$.
\end{proof}

The strict inequality $q_1>q$ is what makes the low-mode sum a positive power of $n$; with $q_1=q$ a logarithm would appear, and the splitting at the frequency $n\simeq\abs w^{-1/b}$ removes it. For $\mathsf h_0$ one may take any $\theta\in(0,1)$ with $\theta>q-1$, since $\abs{\mathsf h_0(z)-\mathsf h_0(z')}\le\min\{2,\abs{z-z'}\}\le2^{1-\theta}\abs{z-z'}^\theta$; for $\mathsf h_1$ the constant $2^{1-\theta}$ comes from points of opposite signs.

\begin{theorem}\label{thm:sharp}
Let $0<q<2$, $d>0$, and let $\mathsf A$ be given by \eqref{eq:endpoint}, \eqref{eq:model} with $\mathsf h=\mathsf h_0$ or $\mathsf h=\mathsf h_1$. Then:
\begin{enumerate}[label=\textup{(\roman*)}]
\item for every $x\in\ell^2$ the problem $u'+\mathsf Au=0$, $u(0)=x$ has a global weak solution, every weak solution satisfies $\dist(u(t),Q)\le e^{-\lambda_1t}\dist(x,Q)$, and $\cA=Q$ is the compact global attractor;
\item $c\,\eps^{-d(2-q)/2}\le\HH_\eps(\cA)\le C\eps^{-d(2-q)/2}$ for small $\eps$; in particular the metric order of $\cA$ equals $d(2-q)/2$ and Theorem~\ref{thm:spectral}\textup{(ii)} is sharp;
\item for $\mathsf h=\mathsf h_0$ solutions are unique and $\cA$ consists of equilibria; for $\mathsf h=\mathsf h_1$ the Cauchy problem with $x=0$ has infinitely many solutions and $\cA$ contains nonconstant complete trajectories.
\end{enumerate}
\end{theorem}

\begin{proof}
Testing the equation with $e_j$ shows that $u$ is a weak solution iff $u\in C([0,T];H)\cap L^2(0,T;V)$ and each coordinate solves the scalar equation $u_j'=-\lambda_j(u_j-a_j\mathsf h(u_j/a_j))$. In terms of $z=u_j/a_j$ this reads $z'=\lambda_j(\mathsf h(z)-z)$: for $\abs z>1$ the excess $\abs z-1$ decays like $e^{-\lambda_jt}$, the interval $[-1,1]$ is invariant, and $\pm1$ are equilibria. Hence $(\abs{u_j(t)}-a_j)_+=e^{-\lambda_jt}(\abs{x_j}-a_j)_+$, which gives the distance estimate. For $\mathsf h_0$ every point of $[-1,1]$ is an equilibrium and $u(t)=P_Qx+e^{-\Lambda t}(x-P_Qx)$. For $\mathsf h_1$ the equation $z'=\lambda_j(z^\theta-z)$ on $(0,1)$ has the solutions
\[
z(t)=\bigl(1-e^{-(1-\theta)\lambda_j(t-\tau)}\bigr)_+^{1/(1-\theta)},\qquad\tau\in\R,
\]
which vanish for $t\le\tau$, and their negatives. Any choice of coordinate solutions with $\abs{u_j(t)}\le\abs{x_j}+a_j$ defines a continuous $H$-valued function, and $\int_0^T\lambda_ju_j^2\le2T\lambda_ja_j^2+x_j^2$ shows $u\in L^2(0,T;V)$; so solutions exist, and for $\mathsf h_1$ independent choices of signs and delays $\tau_j\in[-\infty,\infty]$ give complete trajectories in $Q$ through every point of $Q$, as well as infinitely many solutions starting from $0$. Since bounded complete trajectories lie in $Q$ by the distance estimate, $\cA=Q$; it is compact, invariant and attracts bounded sets. This proves (i) and (iii). In (ii) both bounds follow from Lemma~\ref{lem:cube} and \eqref{eq:endpoint}; the upper bound also follows from Lemma~\ref{lem:endpoint} and Theorem~\ref{thm:spectral}(ii).
\end{proof}

\subsection{A nonunique problem with a single equilibrium}\label{ss:single}
In Theorem~\ref{thm:sharp} the packing realizing the lower bound consists of equilibria. This is not essential: the same entropy is produced by the nonuniqueness of the Cauchy problem at one point.

\begin{theorem}\label{thm:single}
For every $d>0$ and $0<q<2$ there is a single-valued continuous operator on $H=\ell^2(\N;\R^2)$ satisfying \textup{(H1)}, \textup{(H2)}, \textup{(H4$_H$)} with $p=2$ and $D(s)=Ks^q$ in a spectral space with $\lambda_j\ge c_\lambda j^{2/d}$, such that $0$ is the only equilibrium, the Cauchy problem at $0$ is not uniquely solvable, and for every $T>0$ the set $\mathcal R_T(0)$ of values at time $T$ of solutions starting at $0$ satisfies
\[
c_T\,\eps^{-d(2-q)/2}\le\HH_\eps(\mathcal R_T(0))\le\HH_\eps(\cA)\le C\eps^{-d(2-q)/2}\qquad(0<\eps\le\eps_T).
\]
\end{theorem}

\begin{proof}
Let $J(x_1,x_2)=(-x_2,x_1)$ and $\mathsf h(z)=\min\{\abs z^\theta,1\}z/\abs z$ for $z\in\R^2\setminus\{0\}$, $\mathsf h(0)=0$. Then $\abs{\mathsf h(z)-\mathsf h(z')}\le3\abs{z-z'}^\theta$: for $\abs z\ge\abs{z'}>0$ the radial change is at most $\abs{z-z'}^\theta$ and the angular change is at most $\abs{z'}^\theta\min\{2,2\abs{z-z'}/\abs{z'}\}\le2\abs{z-z'}^\theta$. With blocks $u_j\in\R^2$ consider
\[
u_j'+\lambda_j\bigl(u_j-a_j\mathsf h(u_j/a_j)\bigr)+Ju_j=0,\qquad j\ge1,
\]
with $\lambda_j,a_j$ as before (each eigenvalue is now double, which only changes $c_\lambda$). Since $(Jz,z)=0$ and $J$ is bounded, Lemma~\ref{lem:endpoint} and its proof apply with Euclidean lengths in each block and $c_{\mathsf h}=3$, and (H1), (H2) hold. Taking the inner product of a stationary block equation with $Ju_j$, and using that $\mathsf h(u_j/a_j)$ is parallel to $u_j$, gives $\abs{u_j}^2=0$. The substitution $v_j(t)=e^{tJ}u_j(t)$ transforms the system into the radial system $v_j'=-\lambda_j(v_j-a_j\mathsf h(v_j/a_j))$, whose solutions keep a constant direction while nonzero and whose moduli solve the scalar equation of Theorem~\ref{thm:sharp} with $\mathsf h_1$. Therefore $\cA$ is the product of the discs of radii $a_j$, and starting from $0$ one may leave in block $j$ at any time $\tau_j\ge0$ in any direction. At time $T$ the attainable moduli in block $j$ fill $[0,a_j\varrho_j(T)]$ with $\varrho_j(T)=(1-e^{-(1-\theta)\lambda_jT})^{1/(1-\theta)}\ge\varrho_1(T)>0$. So $\mathcal R_T(0)$ contains $\varrho_1(T)$ times the product of discs, and the claim follows from Lemma~\ref{lem:cube} and Theorem~\ref{thm:spectral}.
\end{proof}

Thus the integral funnel through a single point can be as massive, at every scale, as the whole attractor.

\subsection{Optimality of the number of determining functionals}\label{ss:nopt}
The count of Corollary~\ref{cor:Neps} cannot be improved either, even if arbitrary linear functionals are admitted.

\begin{proposition}\label{prop:Nopt}
In the situation of Theorem~\ref{thm:sharp} with $\mathsf h=\mathsf h_0$, let $0<\eps<\diam Q$ and let $\cL\subset V^*$ be an $\eps$-determining set of $n$ functionals for $\cK$. Then $n\ge c\,\eps^{-d(2-q)/2}$ with $c>0$ depending only on $d,q$. Together with Corollary~\ref{cor:Neps}, $N(\eps)\asymp\eps^{-d(2-q)/2}$ for small $\eps$.
\end{proposition}

\begin{proof}
Since $\eps<\diam Q$ and $Q$ consists of equilibria, $n\ge1$. The common kernel of $\cL$ meets $\spn\{e_1,\dots,e_{2n}\}$ in a subspace $L$ of dimension $k\ge n$. Let $x$ be an extreme point of the polytope $L\cap[-a_{2n},a_{2n}]^{2n}$ and $\Sigma=\{j\le2n:\abs{x_j}=a_{2n}\}$. If some nonzero $v\in L$ vanished on $\Sigma$, then $x\pm tv$ would belong to the polytope for small $t>0$; hence $v\mapsto(v_j)_{j\in\Sigma}$ is injective on $L$ and $\#\Sigma\ge k\ge n$. Thus $\abs x\ge\sqrt n\,a_{2n}$, and $\pm x\in Q$ are equilibria on which all $\ell\in\cL$ vanish. Therefore $2\sqrt n\,a_{2n}=2^{1/2-b}n^{-b}\le\eps$.
\end{proof}

\subsection{Necessity of the hypotheses}\label{ss:necessity}
Two examples show what is lost when \textup{(H4$_H$)} is weakened: without the coercive term nothing better than the entropy of the unit ball of $V$ can be expected, and with a compact seminorm in place of the norm of $H$ no rate better than $o(\eps^{-d})$ holds.

\begin{proposition}\label{prop:ball}
Let $V$ be as above and let $\mathsf J=\Lambda\colon V\to V^*$ be the Riesz map and $\mathsf P$ the metric projection of $V$ onto its unit ball $B_V$. The operator $\mathsf A_0=\mathsf J(I-\mathsf P)$ is continuous and monotone, satisfies \textup{(H1)}, \textup{(H2)} with $p=2$, and hence \textup{(H3)} with $C\equiv0$; the global attractor of $u'+\mathsf A_0u=0$ is $\cA=B_V$, and
\[
c\,\eps^{-d}\le\HH_\eps(\cA)\le C\eps^{-d}.
\]
In particular Theorem~\ref{thm:oneshot} is sharp for monotone operators, and no bound better than the one given by boundedness in $V$ follows from \textup{(H1)--(H3)}.
\end{proposition}

\begin{proof}
With the inner product $(x,y)_V=\sum_j\lambda_jx_jy_j$ of $V$, $\ip{\mathsf A_0x-\mathsf A_0y}{x-y}=((I-\mathsf P)x-(I-\mathsf P)y,x-y)_V\ge0$ because $\mathsf P$ is a metric projection in the Hilbert space $V$; moreover $\norm{\mathsf A_0x}_{V^*}\le\norm x_V$ and $\ip{\mathsf A_0x}{x}=(\norm x_V-1)_+\norm x_V\ge\frac12\norm x_V^2-\frac12$. Points of $B_V$ are equilibria. For $x\notin B_V$ (possibly $x\notin V$) let $v(\tau)=e^{-\Lambda\tau}x$ and $m(\tau)=\norm{v(\tau)}_V$, a strictly decreasing function which is finite for $\tau>0$ and crosses the value $1$ at a unique $\tau_*>0$. Since $\mathsf A_0v=(1-1/m)\Lambda v$ when $m>1$, the function $u(t)=v(\tau(t))$ solves the equation if $\dd\tau/\dd t=1-1/m(\tau)$, $\tau(0)=0$; $\tau(t)\uparrow\tau_*$ as $t\to\infty$ because $m'(\tau_*)$ is finite and negative, and $\int_0^Tm^2\dd t\le C_T\int_0^{\tau_*}m^2\dd\tau\le C_T\abs x^2/2$, so $u$ is a weak solution; it is unique by monotonicity. If $\abs x\le R$ then $m(\tau)\le R\sup_j\lambda_j^{1/2}e^{-\lambda_j\tau}\to0$, so there is $\tau_R$ with $\tau_*\le\tau_R$; as $\dd\tau/\dd t\ge\eta/(1+\eta)$ while $m>1+\eta$, all such trajectories enter $(1+\eta)B_V$ before the time $\tau_R(1+\eta)/\eta$ and stay there. Hence $B_V$ attracts bounded sets of $H$, and $\cA=B_V$. The upper entropy bound is Lemma~\ref{lem:ellipsoid}. For the lower bound, $B_V$ contains the $n$-dimensional Euclidean ball of radius $\lambda_n^{-1/2}=n^{-1/d}$, which cannot be covered by fewer than $(n^{-1/d}/\eps)^n$ balls of radius $\eps$; take $n=\lfloor(2\eps)^{-d}\rfloor$.
\end{proof}

We now replace the norm of $H$ in the defect by a compact seminorm.

\begin{proposition}\label{prop:noseminorm}
Let $b_0>\varsigma/2$, $a_j=j^{-1/2-b_0}$ and $\mathsf A=\Lambda(I-P_Q)$ with the cube $Q$ built from this sequence. Then for every $q\in[1,2)$,
\[
\ip{\mathsf Ax-\mathsf Ay}{x-y}\ge\norm{x-y}_V^2-\mu_q(x-y)^q,\qquad\mu_q(w)=\Bigl(\sum_j\lambda_j(2a_j)^{2-q}\abs{w_j}^q\Bigr)^{1/q},
\]
and $\mu_q$ is a compact norm on $V$; thus \textup{(H4)} holds with $C(t)=t^q$ for all $q\in[1,2)$. Nevertheless $\cA=Q$ and $\HH_\eps(\cA)\asymp\eps^{-1/b_0}$, where $1/b_0$ may be any number in $(0,d)$.
\end{proposition}

\begin{proof}
We have $\abs{(P_Qx)_j-(P_Qy)_j}\le\min\{\abs{w_j},2a_j\}\le(2a_j)^{2-q}\abs{w_j}^{q-1}$. By H\"older's inequality
\[
\sum_{j>n}\lambda_j(2a_j)^{2-q}\abs{w_j}^q\le\Bigl(4\sum_{j>n}\lambda_ja_j^2\Bigr)^{(2-q)/2}\norm w_V^q,
\]
and $\sum_j\lambda_ja_j^2<\infty$ since $2b_0>\varsigma$; so the tails of $\mu_q^q$ are uniformly small on bounded sets of $V$ and $\mu_q$ is compact. The dynamics is as in Theorem~\ref{thm:sharp}, and the entropy is given by Lemma~\ref{lem:cube}.
\end{proof}

Hence for a general compact seminorm the conclusion of Proposition~\ref{prop:Dstar}, namely $D_*(s)\to0$ without a rate, cannot be improved, and Theorem~\ref{thm:cover} then yields exactly the following.

\begin{corollary}\label{cor:general-seminorm}
Assume \textup{(H1)}, \textup{(H2)}, \textup{(H4)} with $p=2$, $V$ spectral with \eqref{eq:weyl}, $\mu$ an arbitrary compact seminorm and $C$ continuous with $C(0)=0$, $C(t)\le c_3(1+t^2)$. Then $\HH_\eps(\cA)=o(\eps^{-d})$, for every $\eps>0$ finitely many modes are $\eps$-determining, and $N(\eps)=o(\eps^{-d})$. The exponent $d$ cannot be lowered.
\end{corollary}

\begin{proof}
By Proposition~\ref{prop:Dstar}, $\cK$ is a $(2,a/2,D_*)$-family with $D_*(s)\to0$. Then $\Xi_\infty(r)=o(r^{-2})$ in \eqref{eq:spectral-sum}, the $j$-th term is $o(r_j^{-d})$, and the sum is $o(r_m^{-d})$. Likewise $\Phi(\eps)=o(\eps^{-2})$ in Corollary~\ref{cor:Neps}. Sharpness is Proposition~\ref{prop:noseminorm}.
\end{proof}

\begin{remark}[Thresholds]\label{rem:thresholds}
The condition $C_R(t)=o(t)$ in the definition \eqref{eq:sbv} of semibounded variation is not a threshold for the entropy; it is the condition needed for existence via pseudomonotonicity. When the defect is measured in the norm of $H$, the condition $D(s)=o(s)$ places the exponent in the range $[0,d/2]$; for a general compact seminorm the condition $C(t)=o(t)$ gives no restriction beyond the exponent $d$ (in Proposition~\ref{prop:noseminorm} with $1<q<2$ one has $C(t)=t^q=o(t)$ and any exponent in $(0,d)$). The genuine threshold is $q=2$: there the time step $t\simeq r^2/D(3r)$ no longer depends on the scale, the attractor becomes finite-dimensional, and uniqueness holds; for general $p$ the radius $\delta(r)$ in \eqref{eq:delta} becomes independent of the scale at $q=p$ (Theorem~\ref{thm:banach}\textup{(ii)}). For the modulus $s^2\mathrm L(s)^\sigma$ of Theorem~\ref{thm:spectral}\textup{(iv)} uniqueness still holds if $\sigma\le1$ by Osgood's criterion applied to $y'\le2D(\sqrt y)$, and may fail if $\sigma>1$ (already for the scalar equation $u'=u\,\mathrm L(\abs u)^\sigma$ near $u=0$), although the entropy remains polylogarithmic.
\end{remark}

\section{Applications to reaction--diffusion problems}\label{sec:appl}

We apply the abstract results to reaction--diffusion problems in a bounded domain. For a H\"older source the upper bounds follow at once from Theorem~\ref{thm:spectral}; the main effort goes into the lower bound of Theorem~\ref{thm:RDlower}. We then treat maximal monotone graphs and discontinuous reactions.

Let $\Omega\subset\R^d$ be a bounded domain, $H=L^2(\Omega)$, $V=H^1_0(\Omega)$ with $\norm u_V=\abs{\nabla u}_{L^2}$. Then $V$ is spectral, $\lambda_j$ being the Dirichlet eigenvalues of $-\Delta$, and \eqref{eq:weyl} holds with
\begin{equation}\label{eq:LiYau}
c_\lambda=c_d\abs\Omega^{-2/d},\qquad c_d=\frac{4\pi^2d}{(d+2)\,v_d^{2/d}},
\end{equation}
where $v_d$ is the volume of the unit ball of $\R^d$ \cite{LY83}.

\subsection{A H\"older source: upper bounds}\label{ss:holder}
We verify the defect inequality for a non-Lipschitz source and read off the entropy and the number of determining modes.

In this section $p$ denotes the power of the absorption term; the abstract exponent of Sections~\ref{sec:setting}--\ref{sec:det} equals $2$ throughout, and $\Lambda=-\Delta$ is the Dirichlet Laplacian in $H$. Let $p\ge2$, $0<\gamma<1$, $h\in L^2(\Omega)$, $g(s)=\abs s^\gamma\sgn s$, and consider
\begin{equation}\label{eq:RD}
u_t-\Delta u+\abs u^{p-2}u-g(u)=h\ \text{ in }\Omega,\qquad u=0\ \text{ on }\partial\Omega .
\end{equation}
A weak solution on an interval $I$ is a function $u\in L^2_{loc}(I;V)\cap L^p_{loc}(I;L^p(\Omega))$ with $u_t\in L^2_{loc}(I;V^*)+L^{p'}_{loc}(I;L^{p'}(\Omega))$ satisfying \eqref{eq:RD} in the sense of distributions. Such functions are continuous into $H$ and may be tested with themselves and with differences \cite{CV02,KKV14a}. For every $u_0\in H$ a global weak solution exists, and the set $\cA$ of values of bounded complete weak solutions is the global attractor of the multivalued semiflow of all weak solutions \cite{CV02,KKV14a,KKV14b}. Since $g$ is not Lipschitz at $0$ and $-g$ is decreasing, no uniqueness theorem applies.

\begin{theorem}\label{thm:RDupper}
For problem \eqref{eq:RD} the family $\cK$ of bounded complete weak solutions is a $(2,1,D)$-family with
\[
D(s)=K_\gamma s^{1+\gamma},\qquad K_\gamma=2^{1-\gamma}\abs\Omega^{(1-\gamma)/2}.
\]
Consequently, with $c_\lambda$ from \eqref{eq:LiYau}:
\begin{enumerate}[label=\textup{(\roman*)}]
\item $\HH_\eps(\cA)=O(\eps^{-d(1-\gamma)/2})$; more precisely the bound of Theorem~\ref{thm:spectral}\textup{(ii)} holds with $q=1+\gamma$, $a=1$, $K=K_\gamma$;
\item the first $n$ Dirichlet modes are $\eps$-determining as soon as $\lambda_{n+1}>K_\gamma\eps^{\gamma-1}$, so $N(\eps)\le(K_\gamma/c_\lambda)^{d/2}\eps^{-d(1-\gamma)/2}$, and the stability estimate \eqref{eq:stab} holds for any two weak solutions.
\end{enumerate}
\end{theorem}

\begin{proof}
One has $\abs{g(s)-g(t)}\le2^{1-\gamma}\abs{s-t}^\gamma$ (for $st\ge0$ by subadditivity of $s\mapsto s^\gamma$, for $st<0$ by concavity). For two weak solutions, $w=u-v$,
\begin{multline*}
\tfrac12\frac{\dd}{\dd t}\abs w^2+\norm w_V^2+\int_\Omega(\abs u^{p-2}u-\abs v^{p-2}v)w\dd x=\int_\Omega(g(u)-g(v))w\dd x\\
\le2^{1-\gamma}\int_\Omega\abs w^{1+\gamma}\dd x\le K_\gamma\abs w^{1+\gamma},
\end{multline*}
and the third term on the left is nonnegative. Boundedness of $\cA$ in $H$ follows by testing with $u$. Now apply Theorem~\ref{thm:spectral} and Corollary~\ref{cor:Neps}; here $\Phi(\eps)=K_\gamma\eps^{\gamma-1}$.
\end{proof}

\begin{remark}[Variants]\label{rem:RDvariants}
The proof uses only the sign of the absorption term and the H\"older bound for $g$, so the following variants are obtained in the same way.

(a) \emph{Different forces.} If $u_1,u_2$ are weak solutions of \eqref{eq:RD} with forces $h_1,h_2\in L^2_{loc}(I;V^*)$, then \eqref{eq:modes-hyp} holds with $a=\frac12$, $D(s)=K_\gamma s^{1+\gamma}$ and $G=\frac12\norm{h_1-h_2}_{V^*}^2$, so Theorem~\ref{thm:modes} and Proposition~\ref{prop:robust} apply.

(b) \emph{Other absorption terms.} Let $\abs u^{p-2}u$ be replaced by a selection $\sigma_u$ of a maximal monotone graph $\mathfrak G\subset\R^2$, $(u,\sigma_u)\in\mathfrak G$ a.e. If $\cU$ is a translation invariant family of functions in $C(\R;H)\cap L^2_{loc}(\R;V)$, bounded in $H$, such that for all $u,v\in\cU$ the function $y=\abs{u-v}^2$ is locally absolutely continuous and
\[
\tfrac12y'+\norm{u-v}_V^2+\int_\Omega(\sigma_u-\sigma_v)(u-v)\dd x=\int_\Omega(g(u)-g(v))(u-v)\dd x\qquad\text{a.e. on }\R,
\]
then $\cU$ is a $(2,1,K_\gamma s^{1+\gamma})$-family, and \textup{(i)}, \textup{(ii)} hold for $\cA(\cU)$ with the same constants. Whether differences of solutions are admissible test functions, and whether $\cA(\cU)$ is the global attractor, depends on the graph and has to be checked in each case.

(c) \emph{Systems.} Let $u=(u^1,\dots,u^N)$ and $u_t-\mathsf D\Delta u+\phi(u)=\mathsf g(u)+h$, where $\mathsf D$ is a real $N\times N$ matrix with $(\mathsf D\zeta,\zeta)\ge a\abs\zeta^2$, $a>0$, $\phi\colon\R^N\to\R^N$ is continuous and monotone, and $(\mathsf g(z)-\mathsf g(z'))\cdot(z-z')\le K_0\abs{z-z'}^{1+\gamma}$. Then every family as in \textup{(b)} is a $(2,a,K_0\abs\Omega^{(1-\gamma)/2}s^{1+\gamma})$-family in $V=H^1_0(\Omega;\R^N)$, where \eqref{eq:weyl} holds with $c_\lambda N^{-2/d}$ in place of $c_\lambda$. For $\mathsf g(z)=(\abs{z^i}^\gamma\sgn z^i)_{i\le N}$ one may take $K_0=2^{1-\gamma}N^{(1-\gamma)/2}$.
\end{remark}

\subsection{Nonuniqueness and lower bounds}\label{ss:lower}
We now show that for $h=0$ the attractor of \eqref{eq:RD} is indeed infinite-dimensional, with at least polynomial entropy. Let
\[
E(u)=\int_\Omega\Bigl(\tfrac12\abs{\nabla u}^2+\tfrac1p\abs u^p-\tfrac1{1+\gamma}\abs u^{1+\gamma}\Bigr)\dd x .
\]

\begin{theorem}\label{thm:RDlower}
Let $h=0$ in \eqref{eq:RD}. Then:
\begin{enumerate}[label=\textup{(\roman*)}]
\item the Cauchy problem with $u(0)=0$ has infinitely many weak solutions;
\item for every exponent
\[
\mathsf d<\underline{\mathsf d}_\gamma:=\frac{2d(1-\gamma)(2+\gamma)}{4(2+\gamma)+d\gamma(1+\gamma)}
\]
there are $c>0$, $\eps_0>0$ such that $\HH_\eps(\cA)\ge c\,\eps^{-\mathsf d}$ for $0<\eps\le\eps_0$; in particular $\dimB\cA=\infty$, and the metric order of $\cA$ lies in $[\underline{\mathsf d}_\gamma,\,d(1-\gamma)/2]$.
\end{enumerate}
\end{theorem}

The proof occupies the rest of this subsection. The energy $E$ is negative on spheres of arbitrarily large dimension $j$ made of small disjoint bumps. The regularized equations \eqref{eq:RDn} have odd semigroups along which the regularized energy decreases, so the genus of such a sphere is inherited by a low-energy part of their attractors and, in the limit, by a set $\mathcal M_j\subset\cA$ whose elements have norms bounded below (Lemma~\ref{lem:genusA}). A fractional regularity estimate (Lemma~\ref{lem:Linfty}) allows us to project $\mathcal M_j$ onto finitely many modes without losing its norm, and a covering lemma for sets of large genus in $\R^m$ (Lemma~\ref{lem:genus}) gives the lower bound.

We use the Krasnosel'skii genus $\gen$ \cite[Ch.~7]{Rab86}: for a closed symmetric set $\mathcal S\subset X\setminus\{0\}$ in a Banach space $X$, $\gen(\mathcal S)$ is the least $n$ such that there is an odd continuous map $\mathcal S\to\R^n\setminus\{0\}$. Three standard facts are needed: \textup{(G1)} if there is an odd continuous map $\mathcal S\to\mathcal S'$ then $\gen(\mathcal S)\le\gen(\mathcal S')$; \textup{(G2)} a compact $\mathcal S$ has a closed symmetric neighborhood $\mathcal O_\delta(\mathcal S)=\{x:\dist(x,\mathcal S)\le\delta\}$, $\delta>0$, with $\gen(\mathcal O_\delta(\mathcal S))=\gen(\mathcal S)$; \textup{(G3)} the image of the unit sphere $S^{j-1}$ of $\R^j$ under an odd continuous map into $X\setminus\{0\}$ has genus at least $j$.

\begin{lemma}[Covering sets of large genus]\label{lem:genus}
Let $\mathcal S\subset\R^m$ be compact and symmetric with $\abs x\ge\rho>0$ on $\mathcal S$ and $\gen(\mathcal S)\ge k$, where $2\le k\le m-1$. Then for every $\eps>0$,
\[
N_\eps(\mathcal S)\ge\Bigl(\frac{\rho\sqrt{k-1}}{2\eps\sqrt{em}}\Bigr)^{k-1}.
\]
\end{lemma}

\begin{proof}
If a linear subspace $L\subset\R^m$ of dimension $m-k+1$ did not meet $\mathcal S$, the orthogonal projection onto $L^\perp\cong\R^{k-1}$ would be an odd continuous map $\mathcal S\to\R^{k-1}\setminus\{0\}$, so $\gen(\mathcal S)\le k-1$. Hence $\mathcal S$ meets every such $L$. Let $\mathcal S$ be covered by $N$ balls of radius $\eps$, each meeting $\mathcal S$, and pick a point $y_i\in \mathcal S$ in the $i$-th ball. Every $L$ contains a point of $\mathcal S$, which lies within $2\eps$ of some $y_i$; thus $\dist(y_i/\abs{y_i},L)\le2\eps/\rho=:\eta$. If $L$ is distributed according to the invariant probability measure on the Grassmannian, then for any fixed unit vector $\mathsf u$ the random variable $\dist(\mathsf u,L)^2$ has the Beta distribution with parameters $\alpha_1=\frac{k-1}2$ and $\alpha_2=\frac{m-k+1}2\ge1$, so that
\[
1\le N\,\mathbb P\bigl(\dist(\mathsf u,L)\le\eta\bigr)\le N\,\frac{\eta^{2\alpha_1}}{\alpha_1\mathrm B(\alpha_1,\alpha_2)} .
\]
Finally $\mathrm B(\alpha_1,\alpha_2)\ge\int_0^{\alpha_1/(\alpha_1+\alpha_2)}t^{\alpha_1-1}(1-t)^{\alpha_2-1}\dd t\ge\frac1{\alpha_1}\bigl(\frac{\alpha_1}{\alpha_1+\alpha_2}\bigr)^{\alpha_1}e^{-\alpha_1}$, because $(1-t)^{\alpha_2-1}\ge(1+\alpha_1/\alpha_2)^{-(\alpha_2-1)}\ge e^{-\alpha_1}$ on the interval of integration. Hence $1\le N(e\eta^2m/(k-1))^{(k-1)/2}$, where $e$ is Euler's number.
\end{proof}

\begin{lemma}[A priori bounds]\label{lem:Linfty}
Let $h=0$ and let $g_*\colon\R\to\R$ be continuous and odd with $0\le g_*(s)\le s^\gamma$ for $s\ge0$. Every bounded complete weak solution of $u_t-\Delta u+\abs u^{p-2}u=g_*(u)$ satisfies, for all $t\in\R$ and all $\beta\in[1,2)$,
\[
\abs{u(t,x)}\le1\ \text{ a.e. in }\Omega,\qquad\abs{\Lambda^{\beta/2}u(t)}\le R_\beta:=\frac{2\abs\Omega^{1/2}}{2-\beta}\,e^{-\beta/2}\lambda_1^{\beta/2-1}.
\]
In particular $\norm{u(t)}_V\le R_V:=R_1=2\abs\Omega^{1/2}(e\lambda_1)^{-1/2}$. If $g_*=g$, then moreover, for every $\beta\in[2,2+\gamma)$,
\[
\sup_{t\in\R}\abs{\Lambda^{\beta/2}u(t)}\le R_\beta<\infty,
\]
where for these $\beta$ the constant $R_\beta$ is the one given at the end of the proof; it depends only on $\beta,\gamma,p,\abs\Omega$ and $\lambda_1$.
\end{lemma}

\begin{proof}
Test the equation with $(u-1)_+$. Since $s^{p-1}-g_*(s)\ge0$ for $s\ge1$, we get $\frac{\dd}{\dd t}\abs{(u-1)_+}^2\le-2\lambda_1\abs{(u-1)_+}^2$, and boundedness on $(-\infty,t]$ gives $(u-1)_+\equiv0$; similarly for $(u+1)_-$. Then $\mathsf r=g_*(u)-\abs u^{p-2}u$ satisfies $\abs{\mathsf r}\le1$ a.e.\ (both terms have the sign of $u$ and modulus at most $1$), hence $\abs{\mathsf r(t)}\le\abs\Omega^{1/2}$ in $H$, and, since $u$ is bounded in $H$, $u(t)=\int_{-\infty}^te^{-\Lambda(t-s)}\mathsf r(s)\dd s$. The operator norm of $\Lambda^{\beta/2}e^{-\Lambda\tau}$ in $H$ equals $\sup_j\lambda_j^{\beta/2}e^{-\lambda_j\tau}$, which is at most $(\beta/(2e\tau))^{\beta/2}$ for $\tau\le\beta/(2\lambda_1)$ and at most $\lambda_1^{\beta/2}e^{-\lambda_1\tau}$ for $\tau\ge\beta/(2\lambda_1)$. Integrating these two bounds we find
\[
\int_0^\infty\norm{\Lambda^{\beta/2}e^{-\Lambda\tau}}\dd\tau\le\frac{2e^{-\beta/2}\lambda_1^{\beta/2-1}}{2-\beta}\qquad(0<\beta<2),
\]
which gives the bound for $\beta\in[1,2)$.

Let now $g_*=g$ and $0<\varsigma<\gamma$. For $\delta\in(0,1]$ put $g^\delta(z)=g(z)$ for $\abs z\ge\delta$ and $g^\delta(z)=\delta^{\gamma-1}z$ for $\abs z\le\delta$. Then $g^\delta$ is Lipschitz with constant $\delta^{\gamma-1}$, $g^\delta(0)=0$ and $\abs{g-g^\delta}\le\delta^\gamma$. Recall that for a Lipschitz function $\mathsf G$ with $\mathsf G(0)=0$ and $v\in V=H^1_0(\Omega)$ one has $\mathsf G(v)\in V$ and $\norm{\mathsf G(v)}_V\le\operatorname{Lip}(\mathsf G)\norm v_V$ on every open set $\Omega$ (approximate $v$ in $V$ by $\varphi_k\in C_c^\infty(\Omega)$: the functions $\mathsf G(\varphi_k)$ are Lipschitz with compact support, bounded in $V$, and converge to $\mathsf G(v)$ in $H$). Hence for $v\in V$ with $\abs v\le1$ a.e.\ we have $g^\delta(v)\in V$, $\norm{g^\delta(v)}_V\le\delta^{\gamma-1}\norm v_V$ and $\abs{g(v)-g^\delta(v)}\le\delta^\gamma\abs\Omega^{1/2}$ in $H$. Consequently the functional $\mathsf K(\varrho,f)=\inf\{\abs{f_0}+\varrho\norm{f_1}_V:\ f=f_0+f_1,\ f_1\in V\}$ satisfies
\[
\mathsf K(\varrho,g(v))\le\min\bigl\{\abs\Omega^{1/2},\ 2\abs\Omega^{(1-\gamma)/2}\norm v_V^\gamma\varrho^\gamma\bigr\}\qquad(\varrho>0).
\]
Indeed, the first bound corresponds to $f_1=0$; the second corresponds to $f_1=g^\delta(v)$ with $\delta=\varrho\norm v_V\abs\Omega^{-1/2}$ if this number lies in $(0,1]$, it is weaker than the first one if this number exceeds $1$, and for $v=0$ there is nothing to prove. On the other hand, for $f=\sum_jf_je_j\in H$ a minimization in each mode gives $\inf\{\abs{f_0}^2+\varrho^2\norm{f_1}_V^2\}=\sum_j\varrho^2\lambda_jf_j^2/(1+\varrho^2\lambda_j)\le\mathsf K(\varrho,f)^2$, and since $\int_0^\infty\varrho^{1-2\varsigma}\lambda(1+\varrho^2\lambda)^{-1}\dd\varrho=\lambda^\varsigma\pi/(2\sin\pi\varsigma)$ for $\lambda>0$,
\[
\begin{aligned}
\abs{\Lambda^{\varsigma/2}f}^2&=\frac{2\sin\pi\varsigma}{\pi}\int_0^\infty\varrho^{-2\varsigma-1}\sum_j\frac{\varrho^2\lambda_jf_j^2}{1+\varrho^2\lambda_j}\dd\varrho\\
&\le\frac{2\sin\pi\varsigma}{\pi}\int_0^\infty\varrho^{-2\varsigma-1}\mathsf K(\varrho,f)^2\dd\varrho .
\end{aligned}
\]
For $f=g(v)$ the last integral is at most $2\abs\Omega^{1-\gamma}\norm v_V^{2\gamma}/(\gamma-\varsigma)+\abs\Omega/(2\varsigma)$ (split it at $\varrho=1$). Moreover $z\mapsto\abs z^{p-2}z$ is Lipschitz on $[-1,1]$ with constant $p-1$, so $\norm{\abs v^{p-2}v}_V\le(p-1)\norm v_V$ and $\abs{\Lambda^{\varsigma/2}(\abs v^{p-2}v)}\le\lambda_1^{(\varsigma-1)/2}(p-1)\norm v_V$. Applying this with $v=u(t)$, $\norm{u(t)}_V\le R_V$, we obtain $\abs{\Lambda^{\varsigma/2}\mathsf r(t)}\le M_\varsigma$ for all $t\in\R$, where $M_\varsigma$ depends only on $\varsigma,\gamma,p,\abs\Omega,\lambda_1$. Finally let $\beta\in[2,2+\gamma)$ and $\varsigma=(\beta-2+\gamma)/2\in(\beta-2,\gamma)$. By the formula for $u(t)$ (applied to $P_nu$, with $n\to\infty$) and by the integral bound displayed above, used with $\beta-\varsigma\in(0,2)$ in place of $\beta$,
\[
\abs{\Lambda^{\beta/2}u(t)}\le M_\varsigma\int_0^\infty\norm{\Lambda^{(\beta-\varsigma)/2}e^{-\Lambda\tau}}\dd\tau\le\frac{2M_\varsigma}{2-\beta+\varsigma}\,e^{-(\beta-\varsigma)/2}\lambda_1^{(\beta-\varsigma)/2-1}=:R_\beta .\qedhere
\]
\end{proof}

\emph{Regularized problems.} For $n\in\N$ let $g_n(s)=g(s)$ for $\abs s\ge1/n$ and $g_n(s)=n^{1-\gamma}s$ for $\abs s\le1/n$; thus $g_n(s)=\min\{s^\gamma,n^{1-\gamma}s\}$ for $s\ge0$, $g_n$ is odd and globally Lipschitz, $\abs{g_n-g}\le n^{-\gamma}$, and the primitives satisfy $0\le\mathcal G(s)-\mathcal G_n(s)\le n^{-(1+\gamma)}/(1+\gamma)$, $\mathcal G(s)=\abs s^{1+\gamma}/(1+\gamma)$. The problem
\begin{equation}\label{eq:RDn}
u_t-\Delta u+\abs u^{p-2}u=g_n(u),\qquad u|_{\partial\Omega}=0,
\end{equation}
is a Lipschitz perturbation of the gradient flow of a convex functional, so it generates a continuous semigroup $S_n(t)$ on $H$ \cite{Bre73,Tem97}; $S_n(t)$ is odd, the comparison principle holds for \eqref{eq:RDn}, and $E_n(u)=\int_\Omega(\frac12\abs{\nabla u}^2+\frac1p\abs u^p-\mathcal G_n(u))$ is nonincreasing along trajectories starting in $V\cap L^p(\Omega)$. The estimates leading to a bounded absorbing set in $H$ and in $V$ are uniform in $n$, so $S_n$ has a global attractor $\cA_n$, and by Lemma~\ref{lem:Linfty} (with $g_*=g_n$) all $\cA_n$ lie in $\{\abs u\le1\}\cap R_VB_V$. Note that $E\le E_n\le E+\abs\Omega n^{-(1+\gamma)}/(1+\gamma)$.

\begin{lemma}[Passage to the limit]\label{lem:limit}
Let $u_n$ be weak solutions of \eqref{eq:RDn} on an interval $I$ with $\abs{u_n}\le1$ a.e.\ and $\sup_n\sup_{t\in I}\norm{u_n(t)}_V<\infty$. Then a subsequence converges in $C_{loc}(I;H)$ to a weak solution $u$ of \eqref{eq:RD} with $h=0$. If $I=\R$, then $u\in\cK$; in particular $\cA$ is compact in $H$.
\end{lemma}

\begin{proof}
The derivatives $u_n'$ are bounded in $L^\infty(I;V^*)$, and $u_n(t)$ lies in a fixed compact subset of $H$. By the Arzel\`a--Ascoli theorem in $C_{loc}(I;V^*)$ and the inequality $\abs w^2\le\norm w_V\norm w_{V^*}$, a subsequence converges in $C_{loc}(I;H)$ and a.e.\ in $I\times\Omega$. Since $g_n\to g$ uniformly and all functions are bounded by $1$, $g_n(u_n)\to g(u)$ and $\abs{u_n}^{p-2}u_n\to\abs u^{p-2}u$ in $L^2_{loc}(I;H)$, and we may pass to the limit in the equation. The last assertion follows by applying the same argument to sequences in $\cK$ (with $g_n$ replaced by $g$), using Lemma~\ref{lem:Linfty}.
\end{proof}

\begin{proof}[Proof of Theorem~\ref{thm:RDlower}\textup{(i)}]
Let $\varphi_1>0$ be the first Dirichlet eigenfunction with $\max\varphi_1=1$, and let $z_n$ solve $z'=\mathsf f(z):=z^\gamma-\lambda_1z-z^{p-1}$, $z(0)=1/n$. For large $n$, $\mathsf f>0$ on $[1/n,z_*)$, where $z_*\le1$ is the first positive zero of $\mathsf f$, so $z_n$ increases, stays in $[1/n,z_*)$ where $g_n(z)=z^\gamma$, and $z_n(t)\ge z_\infty(t)$, the function defined by $\int_0^{z_\infty(t)}\dd s/\mathsf f(s)=t$; note $z_\infty(t)>0$ for $t>0$. Because $g_n(s)/s$ is nonincreasing on $(0,\infty)$ and $\varphi_1^{p-1}\le\varphi_1$, the function $z_n(t)\varphi_1(x)$ is a subsolution of \eqref{eq:RDn}, so $u_n(t)=S_n(t)(\varphi_1/n)\ge z_n(t)\varphi_1\ge z_\infty(t)\varphi_1$, while $0\le u_n\le1$ by comparison with the constants $0$ and $1$. The functions $u_n$ are bounded in $L^\infty(0,T;H)\cap L^2(0,T;V)$ with $u_n'$ bounded in $L^2(0,T;V^*)$; by the Aubin--Lions lemma a subsequence converges in $L^2(0,T;H)$ and a.e., and as in Lemma~\ref{lem:limit} the limit $u$ is a weak solution of \eqref{eq:RD} with $h=0$, $u(0)=\lim\varphi_1/n=0$ and $u(t)\ge z_\infty(t)\varphi_1\not\equiv0$. For each $\tau\ge0$ the function equal to $0$ on $[0,\tau]$ and to $\pm u(\cdot-\tau)$ afterwards is again a weak solution starting from $0$.
\end{proof}

\begin{lemma}[Sets of large genus in the attractor]\label{lem:genusA}
Let $h=0$. There are $c_*,c_{**}>0$ and $j_0$ such that for $j\ge j_0$ the set
\[
\mathcal M_j=\{u\in\cA:\ E(u)\le-\mathfrak e_j\},\qquad\mathfrak e_j=c_*\,j^{-\frac{2(1+\gamma)}{d(1-\gamma)}},
\]
is compact and symmetric, $\gen(\mathcal M_j)\ge j$, and $\abs u\ge\rho_j:=c_{**}\,j^{-\frac{2}{d(1-\gamma)}}$ for all $u\in \mathcal M_j$.
\end{lemma}

\begin{proof}
\emph{Step 1: a sphere of low energy.} Fix $\varphi\in C_c^\infty(\R^d)$ supported in the unit ball with $0\le\varphi\le1$, $\varphi\not\equiv0$, and put $\mathsf a_0=\int\abs{\nabla\varphi}^2$, $\mathsf b_0=\int\varphi^{1+\gamma}$. Let $x_0+[0,\ell_0]^d\subset\Omega$. For $k\in\N$ this cube contains $k$ disjoint balls $B(x_i,\ell)$ with $\ell=\ell_0/(2\lceil k^{1/d}\rceil)$; let $\varphi_i(x)=\varphi((x-x_i)/\ell)$. For $\mathsf t\in\R^k$ the supports are disjoint, so $E(\sum_i\mathsf t_i\varphi_i)=\sum_i\mathsf e(\mathsf t_i)$ with
\[
\begin{aligned}
\mathsf e(\tau)&=\tfrac{\mathsf a_0}2\ell^{d-2}\tau^2-\tfrac{\mathsf b_0}{1+\gamma}\ell^d\abs\tau^{1+\gamma}+\tfrac1p\ell^d\abs\tau^p\!\int\!\varphi^p\\
&\le\ell^d\abs\tau^{1+\gamma}\Bigl[\tfrac{\mathsf a_0}{2\ell^2}\abs\tau^{1-\gamma}-\tfrac{\mathsf b_0}{1+\gamma}+\tfrac{\mathsf b_0}p\abs\tau^{p-1-\gamma}\Bigr].
\end{aligned}
\]
Put $\tau_*=(\mathsf b_0/(2(1+\gamma)\mathsf a_0))^{1/(1-\gamma)}$ and $\tau_\ell=\tau_*\ell^{2/(1-\gamma)}$. There is $\ell_*>0$ such that for $\ell\le\ell_*$ we have $\tau_\ell\le1$ and $\mathsf e(\tau)\le-\frac{\mathsf b_0}{2(1+\gamma)}\ell^d\abs\tau^{1+\gamma}\le0$ for all $\abs\tau\le\tau_\ell$ (we used $\int\varphi^p\le\mathsf b_0$). Now let $k=2j$ and choose vectors $\mathsf v_1,\dots,\mathsf v_k\in\R^j$ any $j$ of which are linearly independent. There is $\vartheta_0>0$ such that for every unit vector $s\in\R^j$ fewer than $j$ of the numbers $\abs{(\mathsf v_i,s)}$ are smaller than $\vartheta_0$. With $\chi(z)=\max\{-1,\min\{z,1\}\}$ define
\[
\Psi_j(s)=\tau_\ell\sum_{i=1}^{k}\chi\bigl((\mathsf v_i,s)/\vartheta_0\bigr)\varphi_i,\qquad s\in S^{j-1}.
\]
$\Psi_j$ is odd and continuous into $V\cap L^\infty(\Omega)$, at least $j+1$ of its coefficients have modulus $\tau_\ell$ and all have modulus $\le\tau_\ell$, so
\[
E(\Psi_j(s))\le(j+1)\,\mathsf e(\tau_\ell)\le-\frac{\mathsf b_0}{2(1+\gamma)}(j+1)\ell^d\tau_\ell^{1+\gamma}\le-2\mathfrak e_j ,
\]
where $\mathfrak e_j$ is as in the statement; indeed, $(j+1)\ell^d\ge\ell_0^d/(2\cdot4^d)$ and $\ell\ge\ell_0/(4(2j)^{1/d})$. The set $\mathcal S_j=\Psi_j(S^{j-1})$ is compact, symmetric, does not contain $0$, and $\gen(\mathcal S_j)\ge j$ by (G3).

\emph{Step 2: transport by the regularized flows.} Fix $j\ge j_0$ and let $n$ be so large that $E_n\le-\frac32\mathfrak e_j$ on $\mathcal S_j$. Since $E_n$ decreases along $S_n$, $S_n(t)\mathcal S_j\subset\{E_n\le-\frac32\mathfrak e_j\}$ for $t\ge0$. Let $\omega_n(\mathcal S_j)\subset\cA_n$ be the $\omega$-limit set of $\mathcal S_j$; it is compact, symmetric and attracts $\mathcal S_j$. The functions in $S_n(t)\mathcal S_j$ are bounded by $1$ (comparison) and bounded in $V$ (because $E_n\le0$ there), and on $V$-bounded subsets of $\{\abs u\le1\}$ the functionals $E_n$, $E$ are lower semicontinuous with respect to convergence in $H$; so $E_n\le-\frac32\mathfrak e_j$ on $\omega_n(\mathcal S_j)$, and in particular $0\notin\omega_n(\mathcal S_j)$. Choose $\delta$ as in (G2) for $\omega_n(\mathcal S_j)$ and $t$ with $S_n(t)\mathcal S_j\subset \mathcal O_\delta(\omega_n(\mathcal S_j))$. By (G1) applied to the odd map $S_n(t)$ and to inclusions,
\[
j\le\gen(\mathcal S_j)\le\gen(S_n(t)\mathcal S_j)\le\gen(\mathcal O_\delta(\omega_n(\mathcal S_j)))=\gen(\omega_n(\mathcal S_j))\le\gen(\mathcal M_{j,n}),
\]
where $\mathcal M_{j,n}=\cA_n\cap\{E_n\le-\tfrac32\mathfrak e_j\}$.

\emph{Step 3: the limit $n\to\infty$.} $\mathcal M_j$ is compact (Lemma~\ref{lem:limit} and lower semicontinuity of $E$), symmetric, and $0\notin \mathcal M_j$. Let $\delta>0$ be as in (G2) for $\mathcal M_j$. We claim $\mathcal M_{j,n}\subset \mathcal O_\delta(\mathcal M_j)$ for large $n$. Otherwise there are $n_i\to\infty$ and complete trajectories $u_{n_i}$ of $S_{n_i}$ in $\cA_{n_i}$ with $E_{n_i}(u_{n_i}(0))\le-\frac32\mathfrak e_j$ and $\dist(u_{n_i}(0),\mathcal M_j)>\delta$. By Lemma~\ref{lem:limit} a subsequence converges in $C_{loc}(\R;H)$ to some $u\in\cK$, and $E(u(0))\le\liminf E(u_{n_i}(0))\le\liminf E_{n_i}(u_{n_i}(0))\le-\frac32\mathfrak e_j$; so $u(0)\in \mathcal M_j$, a contradiction. Therefore $\gen(\mathcal M_j)=\gen(\mathcal O_\delta(\mathcal M_j))\ge\gen(\mathcal M_{j,n})\ge j$.

\emph{Step 4: the norm bound.} If $E(u)\le-\mathfrak e_j$ then
\[
(1+\gamma)\mathfrak e_j\le\int_\Omega\abs u^{1+\gamma}\dd x\le\abs\Omega^{(1-\gamma)/2}\abs u^{1+\gamma}.
\]
\end{proof}

\begin{proof}[Proof of Theorem~\ref{thm:RDlower}\textup{(ii)}]
Fix $\beta\in[1,2+\gamma)$. Let $j\ge\max\{j_0,2\}$ and let $m\ge j+1$ be the least integer with $\lambda_{m+1}^{\beta}\ge4R_\beta^2/\rho_j^2$. Either $m=j+1$ or $\lambda_m^\beta<4R_\beta^2/\rho_j^2$; by \eqref{eq:weyl} and the definition of $\rho_j$, in both cases $m\le Cj^{2/(\beta(1-\gamma))}$ (note that $\beta(1-\gamma)<(2+\gamma)(1-\gamma)<2$). For $u\in \mathcal M_j$ Lemma~\ref{lem:Linfty} gives $\abs{Q_mu}^2\le\lambda_{m+1}^{-\beta}R_\beta^2\le\rho_j^2/4$, hence $\abs{P_mu}\ge\frac{\sqrt3}2\rho_j$. The set $P_m\mathcal M_j\subset P_mH\cong\R^m$ is compact, symmetric, and $\gen(P_m\mathcal M_j)\ge j$ by (G1). Since $P_m$ does not increase distances, Lemma~\ref{lem:genus} gives
\[
N_\eps(\cA)\ge N_\eps(\mathcal M_j)\ge N_\eps(P_m\mathcal M_j)\ge\Bigl(\frac{\sqrt3\,\rho_j\sqrt{j-1}}{4\eps\sqrt{em}}\Bigr)^{j-1}.
\]
For $\eps\le\eps_j:=\sqrt3\rho_j\sqrt{j-1}/(4e\sqrt{em})$ this yields $\HH_\eps(\cA)\ge j-1$. Now $\eps_j\ge c\,j^{-1/\mathsf d(\beta)}$, where
\[
\frac1{\mathsf d(\beta)}=\frac{2}{d(1-\gamma)}-\frac12+\frac1{\beta(1-\gamma)},\qquad\text{so that}\quad\mathsf d(2+\gamma)=\underline{\mathsf d}_\gamma .
\]
Given small $\eps$, choose the largest $j$ with $c\,j^{-1/\mathsf d(\beta)}\ge\eps$; then $\HH_\eps(\cA)\ge j-1\ge c'\eps^{-\mathsf d(\beta)}$. Since $\mathsf d(\beta)$ increases continuously to $\underline{\mathsf d}_\gamma$ as $\beta\uparrow2+\gamma$, the assertion follows.
\end{proof}

\begin{remark}\label{rem:RDgap}
The loss between $\underline{\mathsf d}_\gamma$ and $d(1-\gamma)/2$ comes from the dimension $m$ of the projection needed to see a fixed fraction of the norm. By the same proof, a bound of $\cA$ in $D(\Lambda^{\beta/2})$ with $1\le\beta\le2/(1-\gamma)$ gives the exponent $\mathsf d(\beta)$, and $\mathsf d(\beta)$ reaches $d(1-\gamma)/2$ at $\beta=2/(1-\gamma)$, which is larger than $2+\gamma$. Lemma~\ref{lem:Linfty} gives $\beta<2+\gamma$; the restriction comes from the interpolation estimate for $g(u)$, which uses only that $u(t)$ is bounded in $V\cap L^\infty(\Omega)$. The ratio $\underline{\mathsf d}_\gamma/(d(1-\gamma)/2)$ equals $4(2+\gamma)/(4(2+\gamma)+d\gamma(1+\gamma))$, so the two exponents approach each other as $\gamma\downarrow0$. Heuristically, near a simple zero of $u$ the function $g(u)$ behaves like $\abs{x_1}^\gamma\sgn x_1$, whose Sobolev regularity is below $\gamma+\frac12$; so one should not expect more than $\beta<\frac52+\gamma$, and $\frac52+\gamma<2/(1-\gamma)$ unless $\gamma\le(\sqrt{17}-3)/4\approx0.28$. Closing the gap is therefore likely to require an argument that does not rely on regularity alone.
\end{remark}

\subsection{Maximal monotone graphs}\label{ss:graph}
For a quadratic defect Theorem~\ref{thm:spectral}\textup{(iii)} gives finite fractal dimension with the exponent $d/2$ in the one-sided Lipschitz constant of the reaction term. We state this for the class of problems studied in \cite{PPZ26},
\begin{equation}\label{eq:PPZ}
u_t-\nu\Delta u+\sigma=f(u)+h,\qquad(u,\sigma)\in\mathfrak G\ \text{a.e. in }I\times\Omega,\qquad u|_{\partial\Omega}=0,
\end{equation}
where $\nu>0$, $\mathfrak G\subset\R^2$ is a maximal monotone graph, $h\in L^2(\Omega)$, and $f\colon\R\to\R$ satisfies the one-sided Lipschitz condition $(f(r)-f(s))(r-s)\le L(r-s)^2$ with some $L>0$. (In \cite{PPZ26} the diffusion coefficient is denoted by $\kappa$, and $h=0$.)

\begin{corollary}\label{cor:PPZ}
Let $\cU\subset C(\R;H)\cap L^2_{loc}(\R;V)$ be a translation invariant family, bounded in $H$, such that for all $u,v\in\cU$, with the corresponding selections $\sigma_u,\sigma_v$, the function $y=\abs{u-v}^2$ is locally absolutely continuous and, a.e.\ on $\R$,
\begin{equation}\label{eq:PPZtest}
\tfrac12y'+\nu\norm{u-v}_V^2+\int_\Omega(\sigma_u-\sigma_v)(u-v)\dd x=\int_\Omega(f(u)-f(v))(u-v)\dd x .
\end{equation}
Then
\[
\dimB\cA(\cU)\le1+C_d^*\,\abs\Omega\Bigl(\frac L\nu\Bigr)^{d/2},\qquad C_d^*=C_d'\,c_d^{-d/2},
\]
with $C_d'$ from Theorem~\ref{thm:spectral}\textup{(iii)} and $c_d$ from \eqref{eq:LiYau}; thus $C_d^*$ depends only on $d$.
\end{corollary}

\begin{proof}
Monotonicity of $\mathfrak G$ gives $(\sigma_u-\sigma_v)(u-v)\ge0$ a.e., hence $\frac12y'+\nu\norm{u-v}_V^2\le Ly$: $\cU$ is a $(2,\nu,Ls^2)$-family, and Theorem~\ref{thm:spectral}(iii) applies with $a=\nu$, $K=L$ and $c_\lambda$ from \eqref{eq:LiYau}.
\end{proof}

\emph{Comparison with \cite{PPZ26}.} We refer to the first arXiv version of that preprint. There $\Omega$ is smooth, $h=0$, the graph satisfies a coercivity condition of power type, and $f$ is a bounded $C^1$ function with $f'\le L$. Weak solutions belong to $L^2(0,T;V)$ and to a Lebesgue space on $(0,T)\times\Omega$ dual to the one containing $\sigma$, and uniqueness is proved by testing the difference of two equations with $u-v$ and discarding the term $\nu\norm{u-v}_V^2$. If this test is admissible for any two solutions, then keeping the term gives \eqref{eq:PPZtest}; moreover, the global attractor of the resulting semigroup in $L^2(\Omega)$, being compact and invariant, is the set of values of the bounded complete trajectories, which form a translation invariant family. In that case Corollary~\ref{cor:PPZ} applies and gives a bound of the form $c(1+\abs\Omega(L/\nu)^{d/2})$, which is recalled in \cite{PPZ26} as the bound known for smooth nonlinearities. The bound obtained in \cite{PPZ26} by the method of $\ell$-trajectories is of order $L^d\ln^2L$ as $L\to\infty$, and the gap between the two orders is left open there. A one-dimensional example in \cite{PPZ26}, with about $L^{1/2}$ distinct equilibria, suggests (without proving it) that the order $L^{d/2}$ cannot be improved. Corollary~\ref{cor:PPZ} uses neither differentiability nor boundedness of $f$; the constant $C_d^*$ is large, and we have not tried to optimize it.

\subsection{Discontinuous and multivalued reactions}\label{ss:discontinuous}
The same computation covers reaction terms that are neither continuous nor single-valued. Let $F\colon\R\rightrightarrows\R$ in $u_t-\Delta u+\sigma\in F(u)+h$ satisfy, for selections $\xi\in F(r)$, $\eta\in F(s)$,
\[
(\xi-\eta)(r-s)\le L(r-s)^2+L_\gamma\abs{r-s}^{1+\gamma},\qquad0\le\gamma<1 .
\]
Then $D(s)=Ls^2+L_\gamma\abs\Omega^{(1-\gamma)/2}s^{1+\gamma}$, and $\HH_\eps(\cA)=O(\eps^{-d(1-\gamma)/2})$, $N(\eps)=O(\eps^{-d(1-\gamma)/2})$ for every translation invariant bounded family of complete solutions whose differences are admissible test functions. For $\gamma=0$ this includes bounded reactions with jumps, e.g.\ $F(u)=L_0\,\mathrm{Sgn}(u)$ with $L_0>0$, where $\mathrm{Sgn}$ is the maximal monotone sign graph ($\mathrm{Sgn}(0)=[-1,1]$), so that the reaction is anti-monotone. Here $D(s)=2L_0\abs\Omega^{1/2}s$ is not $o(s)$, and the condition \eqref{eq:sbv} fails for every compact seminorm $\mu$: for $u=t\varphi$, $v=-t\varphi$ with $\varphi\ge0$, $\varphi\not\equiv0$, the contribution of the reaction to $\ip{\xi-\eta}{u-v}$ equals $-4L_0t\int_\Omega\varphi\dd x$, which is not bounded below by $-C_R(2t\mu(\varphi))$ with $C_R(t)=o(t)$, while the diffusion contributes $4t^2\norm\varphi_V^2$ and the term with $\sigma$ is $o(t)$ whenever the graph is single-valued and continuous at $0$. Nevertheless Theorem~\ref{thm:spectral}\textup{(ii)} still gives $\HH_\eps(\cA)=O(\eps^{-d/2})$. Attractors of multivalued equations of this kind are studied in \cite{Val01}.

\section{Concluding remarks}\label{sec:concl}

The covering recursion of Theorem~\ref{thm:cover} converts the energy inequality \eqref{eq:intro-ode} into entropy bounds without any use of a solution operator. For $p=2$ and a spectral space with \eqref{eq:weyl}, a defect of order $s^q$, $0<q<2$, gives $\HH_\eps(\cA)=O(\eps^{-d(2-q)/2})$ and $O(\eps^{-d(2-q)/2})$ modes that are $\eps$-determining. Both exponents are attained within the class of inclusions satisfying \textup{(H1)}, \textup{(H2)}, \textup{(H4$_H$)}: by attractors consisting of equilibria, and by the set of states reachable from a single point of nonuniqueness (Theorems~\ref{thm:sharp} and~\ref{thm:single}, Proposition~\ref{prop:Nopt}). This is the sense in which the bounds are sharp. The constants in Theorem~\ref{thm:spectral} are not optimal, and for an individual system outside the model class the upper bound need not be attained; the equation \eqref{eq:RD} is the main example for which this question is open.

\begin{conjecture}\label{conj:RD}
For problem \eqref{eq:RD} with $h=0$ the upper bound of Theorem~\ref{thm:RDupper} is sharp: $\HH_\eps(\cA)\asymp\eps^{-d(1-\gamma)/2}$. In particular, the metric order of $\cA$ equals $d(1-\gamma)/2$.
\end{conjecture}

Theorem~\ref{thm:RDlower} gives every exponent below $\underline{\mathsf d}_\gamma<d(1-\gamma)/2$; by Remark~\ref{rem:RDgap} the conjecture would follow from the genus argument if $\cA$ were bounded in $D(\Lambda^{1/(1-\gamma)})$. Sharpness in the abstract class does not transfer to a local scalar equation, in which the modes are coupled. We mention four further problems.

\begin{enumerate}[label=\textup{(\arabic*)}]
\item \emph{Integrable coefficients.} Let $1<q<2$ and suppose that \eqref{eq:U3} holds with the right-hand side $g_{u,v}(t)\,y^{q/2}$, where $g_{u,v}$ is bounded only in $L^1_{loc}$, uniformly in the pair (the case $\varrho=2$ of Subsection~\ref{ss:Rdep}). Is $\HH_\eps(\cA)$ polynomially bounded, and is the loss of the factor $1/\iota$ in Proposition~\ref{prop:integrable-sub} necessary? This is the question whether the dependence of the modulus $C_R$ in \eqref{eq:sbv} on a radius measured in $V$ can be removed by integral estimates; for a quadratic modulus the answer is positive (Theorem~\ref{thm:integrable}).
\item \emph{Lower bounds for $p>2$.} Is the exponent $d_V(1-q/p)$ of Theorem~\ref{thm:banach} attained for $p>2$? Is the exponent $d_V(1+(2-q)/p)$ of the one-shot bound of Theorem~\ref{thm:oneshot} attained for $q<2$? For monotone operators the latter bound is sharp by Proposition~\ref{prop:ball}.
\item \emph{Smoothing defects.} Suppose that $V$ is spectral and \eqref{eq:U3} holds with $p=2$ and the defect $K\abs{\Lambda^{-\beta}w}^q$, $\beta>0$, $0<q<2$. If $P_nw\equiv0$ then $\abs{\Lambda^{-\beta}w}\le\lambda_{n+1}^{-\beta}\abs w$, and the argument of Theorem~\ref{thm:modes} shows that $n$ modes are $\eps$-determining as soon as $a\lambda_{n+1}^{1+\beta q}>K\eps^{q-2}$, fewer than in Corollary~\ref{cor:Neps}. Does the entropy improve accordingly? Theorem~\ref{thm:cover} sees only the phase modulus and gives the exponent $d(2-q)/2$.
\item \emph{Unbounded domains.} There $N_\delta(B_V;H)=\infty$, and the compact embedding has to be replaced, for instance, by weighted spaces and tail estimates (see \cite{Zel01} for entropy estimates in unbounded domains and \cite{GKP16} for a reaction--diffusion inclusion in an unbounded domain); whether the common-time argument yields bounds for the entropy per unit volume is open.
\end{enumerate}

\section*{Acknowledgments}
This work was supported by the Office of Naval Research (ONR), United States, grant N00014-24-1-2646.

During the preparation of this work the author used Claude (Anthropic) to assist in checking and writing up mathematical arguments that develop the author's original ideas and results, in improving the language and the organization of the text, and in preparing the \LaTeX{} source, and ChatGPT (OpenAI) to prepare editorial instructions for the revision of the manuscript. After using these tools, the author reviewed and edited the content as needed and takes full responsibility for the content of this paper.

\bibliographystyle{plainnat}
\bibliography{references}

\end{document}